\documentclass{ieja}
\renewcommand\baselinestretch{1.3}
\makeatletter
\def\serieslogo@{}
\def\@setkeywords{\textit{\keywordsname:}\enspace\@keywords\@addpunct.}
\makeatother
\usepackage{amsmath,amssymb,mathtools}
\usepackage{microtype}
\usepackage{xcolor}
\usepackage[hidelinks]{hyperref}
\usepackage{etoolbox}
\makeatletter
\patchcmd{\thebibliography}
  {\@xp\section\@xp*\@xp{\centerline{\refname}}}
  {\section*{\texorpdfstring{\centerline{\refname}}{\refname}}}
  {}{}
\makeatother
\usepackage{enumitem}
\hypersetup{pdftitle={Primitive Noetherian fully prime rings with infinitely many ideals},pdfauthor={Hisaya Tsutsui}}
\newtheorem{theorem}{Theorem}[section]
\newtheorem{proposition}[theorem]{Proposition}
\newtheorem{lemma}[theorem]{Lemma}
\newtheorem{corollary}[theorem]{Corollary}
\theoremstyle{definition}

\newtheorem{example}[theorem]{Example}
\newtheorem{question}[theorem]{Question}
\theoremstyle{remark}
\newtheorem{remark}[theorem]{Remark}

\newcommand{\ann}{\operatorname{ann}}
\newcommand{\Tr}{\operatorname{Tr}}
\newcommand{\Gen}{\operatorname{Gen}}
\newcommand{\Hom}{\operatorname{Hom}}
\newcommand{\Spec}{\operatorname{Spec}}

\newcommand{\Kdim}{\operatorname{Kdim}}
\newcommand{\D}{\mathcal D}
\newcommand{\T}{\mathcal T}
\newcommand{\C}{\mathcal C}
\newcommand{\F}{\mathcal F}
\newcommand{\K}{\mathcal K}

\allowdisplaybreaks
\title[Primitive Noetherian fully prime rings]{Primitive Noetherian fully prime rings with infinitely many ideals}
\author[H. Tsutsui]{Hisaya Tsutsui}
\address{Department of Mathematics\\
Embry-Riddle Aeronautical University\\
3700 Willow Creek Road, Prescott, AZ 86301, USA\\
ORCID: \href{https://orcid.org/0000-0002-2936-2625}{0000-0002-2936-2625}}
\email{Hisaya.Tsutsui@erau.edu}
\begin{document}
\raggedbottom
\setlength{\emergencystretch}{2em}
\clubpenalty=10000
\widowpenalty=10000
\begin{abstract}
By an earlier result of the author, a right and left Noetherian fully prime ring with a least nonzero ideal is primitive on both sides. A natural question is how primitivity is related to the ideal structure of such rings in the absence of a least nonzero ideal. Kase's recent example shows that the Noetherian conditions alone do not ensure primitivity, even for semiprimitive fully prime domains. We give necessary and sufficient conditions for primitivity on either side under the corresponding Noetherian hypothesis via ideal divisibility of finitely generated modules, least nonzero members of families of submodules, and equations unsolvable in the ring but solvable modulo every nonzero proper ideal. We relate these criteria to projective trace ideals and torsion-torsionfree theories. We show that every right and left Noetherian domain of arbitrary characteristic admits a right and left Noetherian and primitive domain extension preserving its ideal lattice and products, with explicit faithful simple modules, their endomorphism rings, and descriptions of the nonzero proper factors. Applied to Kase's domain, our construction yields a fully prime Noetherian domain primitive on both sides, with infinitely many ideals and no least nonzero ideal. Unlike Kase's example, this shows that neither the existence of a least nonzero ideal nor finiteness of the ideal lattice is necessary for primitivity. The two domains have isomorphic ideal lattices with the same ideal products, so these data do not determine primitivity. Quotients of Kase's domain settle the author's earlier existence question for fully prime Noetherian domains with prescribed finite numbers of nonzero proper ideals. We show that Hirano's higher Weyl-algebra examples are Noetherian on neither side, construct a non-Noetherian primitive Goldie domain, establish countable reductions, and correct earlier assertions by the author.
\end{abstract}
\maketitle

\section{Introduction}
A ring $R$ is called fully prime if every ideal is prime (that is, $R$ is a prime ring and every proper ideal is a prime ideal). Fully prime rings were studied by Blair and Tsutsui \cite{BT}. The stronger condition that every nonzero factor ring is a domain was studied by Hirano \cite{Hirano}, who constructed examples with prescribed finite numbers of proper ideals. The existence of right Noetherian fully prime rings with more than one nonzero proper ideal was raised explicitly in \cite[Section~2, p.~72]{T14}. The first Weyl-algebra example of Blair and Tsutsui \cite[Theorem~4.6]{BT} has exactly one nonzero proper ideal and is Noetherian on both sides (see also Whelan \cite[Example~7.2(A)]{Whelan2}). The assertions in my two 2023 articles \cite[p.~119]{Examples} and \cite[Example~1, p.~89]{T23} that the higher rings in Hirano's Weyl-algebra construction are right Noetherian were incorrect; Proposition~\ref{prop:hirano-correction} below proves that these rings are Noetherian on neither side for indices at least two. This does not affect Hirano's original ideal classification. Throughout this paper rings are nonzero, associative with identity, modules are unital, and ideals are two-sided unless a side is specified. Right and left primitivity are distinguished throughout.

By an earlier result of the author, a right and left Noetherian fully prime ring with a least nonzero ideal is primitive on both sides \cite[p.~22, Theorem~1 and Proposition~2]{Super}. For a fully prime ring, superprimeness means that the intersection of all nonzero ideals is nonzero. Since its ideals are linearly ordered by inclusion, this is equivalent to the existence of a least nonzero two-sided ideal. The intersection of all nonzero ideals is called the heart of the ring, denoted by $H(R)$. In Whelan's terminology a fully prime ring with nonzero heart is quasi-primitive \cite{Whelan2}. As recalled in Proposition~\ref{prop:semi}, a right Noetherian fully prime ring is semiprimitive, and a semiprimitive fully prime ring with nonzero heart is primitive on both sides (cf. \cite[Remark~7.1(E)]{Whelan2}). In particular, a right and left Noetherian fully prime ring having only finitely many ideals has a least nonzero ideal and is therefore primitive on both sides. These two sufficient conditions raise a separate question of necessity. A natural question is how primitivity is related to the ideal structure of such rings in the absence of a least nonzero ideal. Our purpose is both to characterize primitivity intrinsically and to determine the extent to which it is controlled by the ideal lattice.

In \cite[p.~22]{Super}, the author conjectured that primitivity, semiprimitivity and superprimeness are equivalent for fully prime rings. More recently, Kase \cite{Kase} constructed a right and left Noetherian fully prime domain with an infinite descending chain of completely prime ideals. His ring is semiprimitive but primitive on neither side, and its heart is zero. This example shows that the two Noetherian conditions alone do not imply primitivity, even for semiprimitive fully prime domains. In particular, it disproves the implication from semiprimitivity to primitivity in the 2019 conjecture and the theorem asserted in the author's 2023 conference proceedings article \cite{T23}. An erratum concerning this theorem has already been submitted to the proceedings editors. By taking the quotients of Kase's domain by its nonzero proper ideals, we obtain, for every integer $n\ge0$, a countable right and left Noetherian domain with exactly $n$ nonzero proper ideals and with every proper ideal completely prime (Corollary~\ref{cor:finite-existence}); every such domain and all its nonzero factors are primitive on both sides. This direct consequence of Kase's construction resolves the finite-ideal existence question in \cite{T14} and provides the examples that the erroneous assertions concerning the right Noetherian condition in \cite{Examples,T23} were intended to supply. Since Kase's domain is not primitive, however, it does not refute either of the converse assertions: that primitivity of a right and left Noetherian fully prime ring requires a least nonzero ideal, or that it requires a finite ideal lattice.

Our construction refutes both of these converse assertions. Applying it to Kase's domain (Example~\ref{ex:kase}), we obtain a right and left Noetherian fully prime domain which is primitive on both sides and has the same infinite descending chain of ideals (Corollary~\ref{cor:newexample}). Its heart is zero. Consequently, neither the existence of a least nonzero ideal nor finiteness of the ideal lattice is necessary for primitivity, even in the class of right and left Noetherian fully prime domains. Whereas Kase's example disproves the implication from semiprimitivity to primitivity, our example disproves the implication from primitivity to superprimeness in the 2019 conjecture. The previously established sufficient conditions for primitivity remain valid. Moreover, the primitive and nonprimitive examples have isomorphic ideal lattices with the same ideal products. Primitivity is therefore not determined by the ideal lattice, even within the class of right and left Noetherian fully prime domains.

Having separated primitivity from the existence of a nonzero heart, we give necessary and sufficient conditions for right primitivity of a right Noetherian fully prime ring and their left-sided analogues (Theorem~\ref{thm:primitive}). In particular, one may require a nonzero finitely generated right module $M$ satisfying $MI=M$ for every nonzero ideal $I$, or a finitely generated right module for which the family of submodules $MI$, as $I$ ranges over nonzero ideals, has a nonzero least member. Another equivalent formulation is the existence of an equation $\sum_i a_ix_i=1$ that has no solution in $R$ but has a solution modulo every nonzero proper ideal. We relate these conditions to projective trace ideals and torsion theories, including the characterization of primitivity by a common simple quotient of projective modules realizing the nonzero ideals (Corollary~\ref{cor:projectiveprimitive}). These results develop the perspective in \cite{T14,Whelan,Whelan2}. We distinguish primitivity from the existence of a least nonzero ideal and show why certain closure properties of the associated torsion radical cannot be assumed even for primitive rings.

The construction is independent of Kase's particular example and is established in a substantially more general setting. For any right and left Noetherian domain $B$, not assumed to be fully prime and of arbitrary characteristic, Theorem~\ref{thm:arbitrary} constructs a right and left primitive, right and left Noetherian domain $R$ containing $B$. Extension and contraction give mutually inverse isomorphisms of their entire ideal lattices, preserving ideal products, prime ideals and completely prime ideals. The theorem also constructs explicit faithful simple modules on both sides, determines their endomorphism rings, and describes the factor rings modulo extensions of nonzero proper ideals of $B$. The characteristic is preserved, as is countability when $B$ is countable. We first give a shorter differential construction for unital $\mathbb Q$-algebras (Theorem~\ref{thm:extension}), which suffices for Corollary~\ref{cor:newexample}. A restricted Ore localization and a skew group ring then remove the $\mathbb Q$-algebra hypothesis, covering, for instance, $\mathbb Z$ and domains of positive characteristic.

The primitive example with zero heart also shows that zero can be primitive without being locally closed in the prime spectrum. Failure of the primitive-to-locally-closed implication of the Dixmier--Moeglin equivalence is known for other classes of Noetherian algebras (see, for example, \cite{BellLeung}); our construction exhibits it within fully prime Noetherian domains. For comparison, we construct a fully prime domain that is right and left primitive and right and left Goldie, but is Noetherian on neither side. Its ideals satisfy the descending chain condition but not the ascending chain condition, and its heart is nonzero (Theorem~\ref{thm:goldie}). The two examples illustrate distinct ideal structures within primitive Goldie fully prime domains.

Independently of the explicit examples, Theorem~\ref{thm:countable} establishes a countable reduction: a right and left Noetherian fully prime ring that is primitive on one or both sides and has infinitely many ideals contains a countable subring with countably infinitely many ideals, retaining both Noetherian conditions, full primeness and the given primitivity properties. If the original ring has zero heart, the subring may also be chosen with zero heart. In particular, the two general assertions concerning primitivity and the necessity of a nonzero heart or of a finite ideal lattice can be tested on countable rings (Corollary~\ref{cor:countable}), even though the explicit example in Corollary~\ref{cor:newexample} already refutes both assertions. Of particular interest is the remaining question of whether every nonzero factor ring of a right primitive ring in this class is right primitive. Proposition~\ref{prop:quotientreduction} shows that any counterexample to this assertion gives a countable counterexample, preserving right primitivity of the ambient ring and nonprimitivity on the right of a specified quotient. The corresponding results hold on the left. The reduction is therefore useful beyond the particular examples constructed here.

Remark~\ref{rem:kase} explains the error, pointed out by Kase, in the passage to a factor ring in the proof in \cite[pp.~87--88]{T23}. Proposition~\ref{prop:hirano-correction} corrects the related assertions concerning the right Noetherian condition in \cite{Examples,T23}. Theorem~\ref{thm:torsion} corrects the assertion about a union of torsion classes in \cite[Section~2, p.~72]{T14}. We also characterize the locally closed prime ideals in terms of the ordinal structure of the ideal chain (Proposition~\ref{prop:spec}).

\section{Preliminaries and a primitive extension theorem}
\subsection{The ideal lattice}
We first recall the ideal-theoretic characterization of fully prime rings.

\begin{lemma}[Blair and Tsutsui \cite{BT}]\label{lem:products}
For a nonzero ring $R$, the following are equivalent.
\begin{enumerate}[label=\textup{(\roman*)}]
\item $R$ is fully prime.
\item $IJ=I\cap J$ for all ideals $I,J$ of $R$, and the ideals of $R$ are linearly ordered by inclusion.
\item The ideals of $R$ are linearly ordered by inclusion, and $I^2=I$ for every ideal $I$.
\end{enumerate}
\end{lemma}
\begin{proof}
Suppose that (i) holds. If $I,J$ are proper and $I\cap J$ is prime, then $IJ\subseteq I\cap J$ implies that $I\subseteq J$ or $J\subseteq I$. Moreover, if $I$ is proper, $I^2$ is a prime ideal, so $I\subseteq I^2$. The assertions for $R$ itself are immediate. This proves (iii). Under (iii), if $I\subseteq J$, then $I=I^2\subseteq IJ\subseteq I$, proving (ii). Finally, under (ii), $IJ\subseteq P$ for a proper ideal $P$ implies that the smaller of $I,J$ is contained in $P$, so $P$ is prime.
\end{proof}

In particular, every nonzero factor ring of a fully prime ring is fully prime. We write
\[
 H(R)=\bigcap_{0\ne I\triangleleft R} I.
\]
The intersection includes $R$ itself. If $H(R)\ne0$, it is the least nonzero ideal of $R$. Conversely, since the ideals are linearly ordered, a nonzero minimal ideal is necessarily the least nonzero ideal.

\begin{proposition}\label{prop:semi}
Every right Noetherian fully prime ring is semiprimitive. If $R$ is semiprimitive and fully prime, and $H(R)\ne0$, then $R$ is both right and left primitive.
\end{proposition}
\begin{proof}
Let $J(R)$ denote the Jacobson radical. By Lemma~\ref{lem:products}, $J(R)^2=J(R)$. Since $J(R)$ is finitely generated as a right ideal, Nakayama's lemma yields $J(R)=0$.

For the second assertion, the intersection of the annihilators of all simple right modules is $J(R)=0$. If every such annihilator were nonzero, their intersection would contain $H(R)$, a contradiction. Thus a faithful simple right module exists. Applying the same argument to left modules proves left primitivity.
\end{proof}

Both assertions are known: the first is noted in \cite{T14}; the least-ideal criterion is recorded in \cite[Proposition~2]{Super} and is a special case of the quasi-primitive criterion in \cite[Remark~7.1(E)]{Whelan2}. We retain the proof here for use throughout this paper. In particular, the same conclusion holds for every nonzero factor ring whose corresponding intersection is nonzero. A finite ideal lattice suffices. The Noetherian condition also supplies the Goldie conditions for each prime factor.

\begin{proposition}\label{prop:strong}
Let $R$ be right and left Noetherian and fully prime. Every nonzero factor ring $T$ of $R$ is right and left Goldie, nonsingular on both sides, and strongly prime on both sides (cf. \cite{HL}), in the following sense: for $0\ne a\in T$ there exist finite subsets $X,Y$ of $T$ such that
\[
 \ann_r(aX)=0,\qquad \ann_l(Ya)=0.
\]
\end{proposition}
\begin{proof}
The ring $T$ is prime and right and left Noetherian. Goldie's theorem (see \cite{GW}) gives the Goldie and nonsingularity assertions and a simple Artinian classical quotient ring. Every nonzero ideal of $T$ contains a regular element. Choose such a regular element $c\in TaT$, and express $c=\sum_{i=1}^m u_iav_i$. If $av_it=0$ for every $i$, then $ct=0$ and $t=0$. Similarly, if $tu_ia=0$ for every $i$, then $tc=0$ and $t=0$. Take $X=\{v_1,\ldots,v_m\}$ and $Y=\{u_1,\ldots,u_m\}$.
\end{proof}

Noetherian fully prime rings need not be simple: the standard example $k+xA_1(k)$, where $k$ is a field of characteristic zero, is right and left Noetherian with precisely one nonzero proper ideal $xA_1(k)$ (see \cite{T14}). In particular, it is primitive on both sides by Proposition~\ref{prop:semi}. Another sufficient condition is finite right Krull dimension (in the module-theoretic sense). The following bound uses the usual strict decrease of module Krull dimension on proper prime factors; see also Kase \cite[Section~9.2]{Kase}.

\begin{proposition}\label{prop:kdim}
If $R$ is right Noetherian and fully prime and $\Kdim(R_R)=d<\omega$, then $R$ has at most $d+1$ proper ideals (at most $d+2$ ideals counting $R$). In particular $R$ and every nonzero factor ring are right and left primitive. The analogous statement holds if $R$ is left Noetherian and has finite left Krull dimension.
\end{proposition}
\begin{proof}
Suppose $Q\subsetneq P\subsetneq R$ are ideals, and put $T=R/Q$. Choose a regular element $c\in P/Q$ using Goldie's theorem. The right ideals $c^nT$ form a strictly descending sequence: equality at any step would imply $cT=T$ by regularity, contrary to $c\in P/Q$. Moreover
\[
 c^nT/c^{n+1}T\cong T/cT\qquad(n\ge0).
\]
The dimensions here exist because the modules are factors of $R_R$, of finite Krull dimension. The defining property of module Krull dimension along descending chains therefore implies $\Kdim((T/cT)_T)<\Kdim(T_T)$. As $R/P$ is a quotient of $T/cT$, and submodule lattices are unchanged when a module is viewed over a ring or its quotient through which the action factors, it follows that
\[
 \Kdim(R/P)<\Kdim(R/Q).
\]
Thus along a strictly ascending chain of proper ideals, the nonnegative integer dimensions of the factor rings strictly decrease, starting at at most $d$. The ideals are linearly ordered, so there are at most $d+1$ proper ideals. Primitivity of every nonzero factor follows from Proposition~\ref{prop:semi}, since the factor has a least nonzero ideal. The left version follows by passage to the opposite ring.
\end{proof}

\subsection{A primitive extension preserving the ideal lattice}
The construction below distinguishes the existence of a faithful simple module from the existence of a least nonzero ideal. The coefficient ring is a domain; its proper factor rings need not be domains for the ideal correspondence. The resulting faithful simple modules have explicit descriptions.

Jordan's work on differential Ore extensions \cite[Lemma~1 and Theorem~1]{Jordan77} gives conditions for ideal contraction and primitivity, using commutators with a central element and maximal right ideals avoiding nonzero differential ideals. Here the coefficient ring is first enlarged by a restricted monic localization, in order to preserve the entire ideal lattice of the original domain and to obtain explicit faithful simple modules on both sides.

We use central indeterminates and the convention that an element is regular if it is neither a left nor a right zero divisor. The classical observation that the monic polynomials form an Ore set over a Noetherian domain appears, in a more general skew polynomial setting, in Cohn \cite[Lemma~1.5.1]{Cohn}. The first lemma records the central-indeterminate case for Noetherian rings, allowing zero divisors. The second restricts the denominators in a domain so that the indeterminate remains noninvertible.

\begin{lemma}[Cf. Cohn \cite{Cohn}]\label{lem:allmonics}
Let $B$ be right and left Noetherian and let $A=B[x]$, where $x$ is central over $B$. The set
\[
 \mathcal M=\{f\in A:f\text{ is monic}\}
\]
is a left and right Ore set of regular elements of $A$.
\end{lemma}
\begin{proof}
Monic polynomials are regular, by their leading coefficients, and $\mathcal M$ contains $1$ and is multiplicatively closed.

Let $a\in A$ and $s\in\mathcal M$. The right $B$-module $A/sA$ is finitely generated by division by the monic polynomial $s$ (if $s=1$, the quotient is zero). It is therefore Noetherian, so the ascending chain of right $B$-submodules generated by the successive classes of $a,ax,ax^2,\ldots$ stabilizes. Thus for some $m\ge 1$ and $b_0,\ldots,b_{m-1}\in B$,
\[
 af\in sA,\qquad f=x^m-\sum_{j=0}^{m-1}x^jb_j.
\]
Since $f$ is monic, this establishes the right Ore condition. The left-hand version follows by passage to the opposite ring. As the elements are regular, $\mathcal M$ is a two-sided denominator set.
\end{proof}

\begin{lemma}\label{lem:oremonic}
If $B$ is a right and left Noetherian domain, the subset
\[
 S=\{f\in B[x]: f\text{ is monic and } f(0)\ne0\}
\]
is a left and right Ore set of regular elements of $B[x]$.
\end{lemma}
\begin{proof}
The set $S$ contains $1$, consists of regular elements, and is multiplicatively closed, since $(fg)(0)=f(0)g(0)$ and $B$ is a domain. Let $A=B[x]$, $a\in A$, and $s\in S$. By Lemma~\ref{lem:allmonics} there is a monic $f\in A$ with $af\in sA$. Write $f=gx^k$ with $k\ge0$, $g$ monic, and $g(0)\ne0$. Then $g\in S$.

Right multiplication by $x$ on $A/sA$ is injective: if $ux=sh$, comparison of constant terms gives $s(0)h(0)=0$, hence $h=h_1x$ and $u=sh_1$. Cancelling $x$ successively in $agx^k\in sA$ yields $ag\in sA$. Thus $S$ satisfies the right Ore condition; the left-hand condition follows by passage to the opposite ring. Regularity gives the two-sided denominator-set assertion.
\end{proof}

For any nonzero unital $\mathbb Q$-algebra $B$, put
\[
 W(B)=B[x][y;\partial_x].
\]
Here $\partial_x$ is the usual derivation, vanishing on $B$, with $\partial_x(x)=1$. Thus $x,y$ commute with $B$ and $yx-xy=1$. Elements have unique normal forms as finite sums $\sum_{i,j}b_{ij}x^iy^j$. The following elementary coefficient-ideal calculation will also be used in Section~\ref{sec:goldie}.

\begin{lemma}\label{lem:weyl}
Let $B$ be a unital $\mathbb Q$-algebra. The maps
\[
 I\longmapsto IW(B),\qquad K\longmapsto K\cap B
\]
give mutually inverse inclusion-preserving bijections between the ideals of $B$ and those of $W(B)$. Moreover $W(B)/IW(B)\cong W(B/I)$ for each proper ideal $I$. If $B$ is a domain, $W(B)$ is a domain.
\end{lemma}
\begin{proof}
The normal form shows that $IW(B)$ is an ideal and consists exactly of the polynomials with coefficients in $I$. This proves the factor-ring statement and $(IW(B))\cap B=I$. To prove the converse let $K$ be an ideal and put $I=K\cap B$. If $K/IW(B)$ is nonzero in $W(B/I)$, choose a nonzero element $f$ of it, of degree $n$ in $y$. Applying the commutator with $x$ exactly $n$ times (using $[y,x]=1$) produces a nonzero polynomial in $x$ with coefficients in $B/I$: the leading coefficient in $y$ is multiplied by $n!$. Applying the commutator with $y$ repeatedly to that polynomial extracts a nonzero coefficient in $B/I$. Here all nonzero integer scalars are units. This contradicts the fact that the image of $K$ has zero intersection with $B/I$. Thus $K=IW(B)$. Finally, the filtration by total degree in $x$ and $y$ has associated graded ring $B[X,Y]$ in two commuting central indeterminates, which is a domain when $B$ is a domain. Therefore $W(B)$ is a domain.
\end{proof}

\begin{theorem}\label{thm:extension}
Let $B$ be a right and left Noetherian domain which is a unital $\mathbb Q$-algebra. There exists a right and left Noetherian domain $R$ containing $B$ with the following properties.
\begin{enumerate}[label=\textup{(\roman*)}]
\item The maps $I\mapsto IR=RI$ and $J\mapsto J\cap B$ are inverse isomorphisms of the lattices of ideals of $B$ and $R$. They preserve products of ideals. In particular, $H(R)=0$ if and only if $H(B)=0$.
\item An ideal $I$ is prime (respectively, completely prime) in $B$ if and only if its extension is prime (respectively, completely prime) in $R$. In particular, if $B$ is fully prime then so is $R$.
\item There is an element $x\in R$ such that $R/xR$ is a faithful simple right module and $R/Rx$ is a faithful simple left module. In particular, $R$ is both right and left primitive. Writing $D=Q_{\mathrm{cl}}(B)$, the endomorphism rings of these right and left modules are isomorphic to $D$ and $D^{\mathrm{op}}$, respectively.
\item If $B$ is countable, so is $R$.
\item For each nonzero proper ideal $I$ of $B$, there is a natural isomorphism
\[
 R/IR\cong C_I[y;\partial_x],
 \qquad C_I=\mathcal M_I^{-1}\bigl((B/I)[x]\bigr),
\]
where $\mathcal M_I$ is the set of all monic polynomials in the central indeterminate $x$ over $B/I$, and $\partial_x$ is the extended derivation vanishing on $B/I$.
\end{enumerate}
\end{theorem}
\begin{proof}
Let $A=B[x]$ and $S$ be as in Lemma~\ref{lem:oremonic}, so the two-sided Ore localization $C=S^{-1}A=AS^{-1}$ exists and contains $A$. It is a domain and is Noetherian on both sides: $A$ is Noetherian by the Hilbert basis theorem, and any right ideal $U$ of $C$ satisfies $U=(U\cap A)C$ since $as^{-1}\in U$ implies $a\in U\cap A$. The left argument uses left fractions.

The derivation $\partial_x$ of $A$ extends uniquely to a derivation $\delta$ of $C$. Indeed, for a central symbol $\varepsilon$ with $\varepsilon^2=0$, the homomorphism
\[
 A\longrightarrow C[\varepsilon]/(\varepsilon^2),
 \qquad a\longmapsto a+\partial_x(a)\varepsilon
\]
sends each $s\in S$ to a unit, with inverse
$s^{-1}-s^{-1}\partial_x(s)s^{-1}\varepsilon$. Its unique extension along the localization has constant component the identity of $C$, and the coefficient of $\varepsilon$ is a derivation. In particular $\delta(s^{-1})=-s^{-1}\delta(s)s^{-1}$. This argument applies also to the localizations of factor rings used below.

Define $R=C[y;\delta]$, with $yc=cy+\delta(c)$ for $c\in C$. It contains $W(B)$ via the polynomial normal forms. The filtration by degree in $y$ has associated graded ring $C[Y]$ with $Y$ central, so the Hilbert basis theorem and the filtered-to-graded argument give both Noetherian conditions. The leading coefficient of a product of nonzero differential polynomials is the product of their nonzero leading coefficients, proving that $R$ is a domain.

We first prove the ideal correspondence without presupposing that the factors of $B$ are domains. For any ideal $J$ of $R$ and $f=\sum_i c_i y^i\in J$, a common left denominator $s\in S$ for the finitely many $c_i$ satisfies $sf\in J\cap W(B)$. Since $s$ is a unit, this implies
\[
 J=R(J\cap W(B))R.
\]
By Lemma~\ref{lem:weyl}, the contraction $J\cap W(B)$ has the form $IW(B)$, where $I=J\cap B$.

Conversely, fix a proper ideal $I$ of $B$. Write $B_I=B/I$ and let $C_I$ be the localization of $B_I[x]$ at \emph{all} monic polynomials. This is a two-sided localization at regular elements by Lemma~\ref{lem:allmonics}, since $B_I$ is Noetherian on both sides. Every element of $S$ has a monic image in $B_I[x]$ and hence a unit image in $C_I$. The quotient homomorphism $B[x]\to C_I$ therefore extends to a homomorphism $\theta_I:C\to C_I$. The derivations agree on polynomials and, by the inverse formula, on fractions, so there is a homomorphism
\[
 \Phi_I:R\longrightarrow C_I[y;\partial_x],
 \qquad \sum_j c_j y^j\longmapsto \sum_j\theta_I(c_j)y^j,
\]
where $\partial_x$ on $C_I$ denotes its extended derivation. The target contains $W(B_I)$, by injectivity of the monic localization. Thus $\ker\Phi_I\cap W(B)=IW(B)$ and $\ker\Phi_I\cap B=I$. This realizes every proper ideal; the unit ideal is realized by $R$ itself.

More precisely, for $c=as^{-1}\in C$, we have $\theta_I(c)=0$ exactly when $a\in I[x]$, since $\theta_I(s)$ is a unit and $B_I[x]$ embeds in $C_I$. Thus $\ker\theta_I=IC$. The same calculation with left fractions gives $\ker\theta_I=CI$. The polynomial normal forms with coefficients on the left and on the right now give
\[
 \ker\Phi_I=IR=RI,
\]
where $IR$ and $RI$ denote sums of products. For any ideal $J$ of $R$, put $I=J\cap B$. The preceding contraction calculation gives $J=RIW(B)R=RIR=IR$. The kernel calculation gives $(IR)\cap B=I$ for each ideal $I$ of $B$. Thus these two maps are inverse order isomorphisms.

We now determine the image of $\Phi_I$ when $I\ne0$. Let $\bar f\in\mathcal M_I$. If $\deg\bar f=0$, then $\bar f=1$ and its lift is $1\in S$. Otherwise choose a monic lift $f\in B[x]$ of the same degree. If $f(0)=0$, choose $0\ne b\in I$ and replace $f$ by $f+b$. Its leading coefficient is unchanged because its degree is positive, and its image modulo $I$ remains $\bar f$. Thus every monic polynomial over $B/I$ has a lift in $S$. Consequently the image of $\theta_I$ contains $(B/I)[x]$ and the inverses of all its monic polynomials. It equals $C_I$. As $\Phi_I$ acts coefficientwise and sends $y$ to $y$, it is surjective. Together with $\ker\Phi_I=IR$, this proves (v). The nonzero-ideal hypothesis is necessary for this argument: when $I=0$ the set $S$ does not contain $x$, and, as the evaluation calculation below shows, $x$ is not a unit in $C$ or in $R$. The localization at all monics inverts $x$, so $\Phi_0$ is not surjective.

The order isomorphism also preserves products, since
\[
 (IR)(LR)=I(RL)R=I(LR)R=(IL)R
\]
for ideals $I,L$ of $B$. An order isomorphism preserves intersections, including the intersection of all nonzero ideals; this proves (i). Preservation of ideal products and the order now proves the equivalence for prime ideals. If $B_I$ is a domain then so are $C_I$ and $C_I[y;\partial_x]$, hence $R/IR$ is a domain by its embedding in this target. Conversely $B_I$ embeds in $R/IR$, so if the latter is a domain then so is $B_I$. This proves (ii).

For (iii), let $D=Q_{\mathrm{cl}}(B)$, the division ring of fractions. It exists by Goldie's theorem. Evaluation at $x=0$ defines a homomorphism $A\to D$ taking every element of $S$ to a unit. Its extension $\theta:C\to D$ satisfies
\[
 \theta(as^{-1})=a(0)s(0)^{-1}.
\]
The kernel is $xC$: if the displayed expression is zero, then $a(0)=0$ and $a\in xA$. Conversely, $x$ maps to zero. The image contains $B$ and the inverses of its nonzero elements, since $x-b\in S$ for $0\ne b\in B$. Therefore $\theta$ is surjective, and
\[
 C/xC\cong D.
\]
As $x$ commutes with all elements of $C$, also $Cx=xC$. The normal forms in $R$ show that $xR$ and $Rx$ are proper one-sided ideals.

Put $V=R/xR$. Any nonzero element of $V$ has a representative $\sum_{i=0}^n c_i y^i$ with $c_n\notin xC$, by deleting terms whose coefficients are in $xC$. From $yx-xy=1$ we get $y^ix=xy^i+iy^{i-1}$ for $i\ge1$. Hence, for $v=\sum_{i=0}^n c_i y^i+xR$,
\[
 vx^n=n!c_n+xR\ne0.
\]
In fact multiplication on the right by $x$ lowers the degree modulo $xR$ by one, killing the constant term. Since $C/xC$ is a division ring and a unital $\mathbb Q$-algebra, there exists $c\in C$ with $(n!c_n)c\equiv1\pmod{xC}$. Thus $vx^nc=1+xR$, so every nonzero element of $V$ generates it. This proves simplicity. For the left module $R/Rx$, use normal forms $\sum y^i c_i$ and $xy^i=y^ix-iy^{i-1}$; multiplication on the left by $x^n$ yields $(-1)^nn!c_n+Rx$, which can be brought to $1+Rx$ by left multiplication by a suitable element of $C$. Hence this module is simple as well.

To show faithfulness, let $J$ be a nonzero ideal of $R$. By (i), choose $0\ne b\in J\cap B$. The unit $x-b\in C$ gives
\[
 1=x(x-b)^{-1}-b(x-b)^{-1}\in xR+J,
 \qquad
 1=(x-b)^{-1}x-(x-b)^{-1}b\in Rx+J.
\]
Thus neither $xR$ nor $Rx$ contains a nonzero ideal, and the two simple modules are faithful.

We record the endomorphism rings. An endomorphism of the cyclic right module $V$ is determined by the image $v$ of $1+xR$, and such an image is possible exactly when $vx=0$. The degree-lowering formula and characteristic zero show that this kernel consists precisely of the classes $c+xR$ with $c\in C$. These classes form a copy of $C/xC\cong D$ as an additive group. Each such class determines the well-defined right-module endomorphism $r+xR\mapsto cr+xR$, since $c$ commutes with $x$. Composition corresponds to multiplication in $C/xC$, so $\operatorname{End}_R(V)\cong D$. For the left module the same calculation with right multiplication by $c$ and the opposite order of composition gives $\operatorname{End}({}_R(R/Rx))\cong D^{\mathrm{op}}$. This completes (iii).

Finally all the operations (forming polynomials, forming fractions and then forming differential polynomials) preserve countability. This proves (iv).
\end{proof}

The preceding construction does not require Kase's example. For instance, it applies already to the commutative domain $B=\mathbb Q[t]$, which is not primitive: the resulting domain is primitive on both sides and has the same ideal lattice as $B$. This instance is not fully prime, but illustrates the scope of the construction.

The following example is due to Kase \cite[Theorem~1.1(1)--(2), Corollaries~7.4 and~8.3]{Kase}. Since the construction is available as a recent preprint, we have checked the underlying mathematical arguments before using the example in our own construction. Detailed proofs of the construction, the classification of its ideals, and both Noetherian conditions, following Kase's arguments, are provided in Appendix~\ref{app:kase}. Using the properties established in Appendix~\ref{app:kase}, we give a short direct proof of the assertions concerning the primitive spectra of this ring.

\begin{example}[Kase]\label{ex:kase}
There is a countable right and left Noetherian domain $R_K$ which is a unital $\mathbb Q$-algebra and whose ideals are precisely
\[
 0,\qquad R_K\supsetneq P_0\supsetneq P_1\supsetneq\cdots,
 \qquad P_n\ne0,\qquad \bigcap_{n\ge0}P_n=0.
\]
Every proper ideal is completely prime, $R_K/P_0\cong\mathbb Q$, and $IJ=I\cap J$ for all ideals $I,J$. The ring has zero heart and is primitive on neither side. Its left and right primitive ideals are exactly the $P_n$; hence every quotient by a nonzero proper ideal is primitive on both sides, and $J(R_K)=0$.
\end{example}
\begin{proof}
Appendix~\ref{app:kase} defines the domain and proves the ideal classification, countability, and both Noetherian conditions by Kase's argument. The construction also gives unital endomorphisms $\pi_n:R_K\to R_K$ with kernels $P_n$ which fix every given finite subset for all sufficiently large $n$.

For completeness, we deduce the primitive spectra directly. A maximal right ideal $M$ is finitely generated, say $M=\sum_{j=1}^r a_jR_K$. Choose $n$ such that $\pi_n(a_j)=a_j$ for all $j$. Since $\pi_n(M)\subseteq M$ and $\pi_n(1)=1$, we have
\[
 M\subseteq \pi_n^{-1}(M)\subsetneq R_K.
\]
Maximality yields equality, so $P_n\subseteq M$. Thus every maximal right ideal contains a nonzero ideal, and the ring is not right primitive. The same argument for maximal left ideals proves left nonprimitivity. For every $n$, the domain $R_K/P_n$ is fully prime, right and left Noetherian, and has a finite ideal lattice. Proposition~\ref{prop:semi} shows that it is primitive on both sides. Pulling back the annihilators of faithful simple modules gives precisely the primitive ideals $P_n$ in $R_K$. Their intersection is zero, so $J(R_K)=0$.
\end{proof}

We note a minor correction to the proof of \cite[Lemma~8.2, p.~14]{Kase}: the hypothetical strict inclusion of $J$ and $\ann_B(M)$ should read $J\subsetneq\ann_B(M)$, rather than the reverse. Indeed $JM=0$ gives $J\subseteq\ann_B(M)$; a strict enlargement would contain $K$ by the hypothesis of that lemma, giving the contradiction $K=K^2\subseteq L$. This correction does not affect the construction or the proofs of both Noetherian conditions. The direct proof above does not require that lemma.

The preceding example is not primitive. Combining it with the differential extension yields a primitive ring with the same ideal lattice.

\begin{corollary}\label{cor:newexample}
There exists a countable right and left Noetherian domain $R$ in which every proper ideal is completely prime, whose ideals are precisely
\[
 R\supsetneq Q_0\supsetneq Q_1\supsetneq Q_2\supsetneq\cdots\supsetneq 0,
 \qquad \bigcap_{n\ge0}Q_n=0.
\]
The ring is both right and left primitive, as is every nonzero factor ring. In particular, a right and left Noetherian fully prime ring can be primitive on both sides and have infinitely many ideals but no least nonzero ideal.
\end{corollary}
\begin{proof}
Take $B=R_K$ from Example~\ref{ex:kase}. Apply Theorem~\ref{thm:extension}, with $Q_n=P_nR$. Its lattice isomorphism proves the stated ideal structure, and (iii) gives both primitivity assertions for $R$. For each $n$, $R/Q_n$ has a finite ideal lattice, so it is primitive on both sides by Proposition~\ref{prop:semi}. Moreover, Theorem~\ref{thm:extension}(v) describes this factor as the differential polynomial ring over the all-monic localization of $(B/P_n)[x]$. In particular $R/Q_0\cong\mathbb Q(x)[y;\partial_x]$ since $B/P_0\cong\mathbb Q$. This covers every nonzero factor ring; the case of the zero ideal is covered by Theorem~\ref{thm:extension}(iii).
\end{proof}

By Proposition~\ref{prop:kdim}, neither regular module of the ring in Corollary~\ref{cor:newexample} can have finite Krull dimension.

\begin{remark}
The primitive example uses only the ideal classification and both Noetherian conditions of Example~\ref{ex:kase}, not its nonprimitivity or Kase's exact computation of module Krull dimension. The extension is a separate construction; it works for any right and left Noetherian domain that is a unital $\mathbb Q$-algebra. The Weyl coefficient-ideal calculation and all-monic Ore localization are standard ingredients; the restricted set of denominators is crucial. Localizing only at monic polynomials with nonzero constant term ensures that $x$ remains a nonunit while $x-b$ is invertible for every $0\ne b\in B$. Localizing at all monics in the original ring would invert $x$ and destroy these particular simple modules. By Theorem~\ref{thm:extension}(v), $x$ does become invertible modulo every nonzero proper ideal of the extension; hence the two explicit simple modules in (iii) are not obtained from these factors. The formula in (v) does not by itself imply that the quotient is primitive for arbitrary $B$ and $I$.
\end{remark}

\begin{remark}
As a consequence, neither right nor left primitivity forces a nonzero heart or a finite ideal lattice, even for domains all of whose proper factors are domains. The ring in Example~\ref{ex:kase} and the ring in Corollary~\ref{cor:newexample} have isomorphic ideal lattices but opposite primitivity behavior. This also shows that the ideal lattice alone does not determine primitivity in this class.
\end{remark}

\subsection{A primitive extension in arbitrary characteristic}
The hypothesis that $B$ is a unital $\mathbb Q$-algebra was used essentially in the differential construction above. We now remove it by replacing differentiation by automorphisms of Laurent polynomial rings. Primitivity of skew Laurent polynomial rings has been studied extensively; see Jordan \cite{Jordan78,Jordan93} and Leroy and Matczuk \cite{LeroyMatczuk}. Jordan's rigidity criterion \cite[Lemma~1(ii)]{Jordan78} gives ideal contraction for skew Laurent extensions when differences of the iterates of a central element are units; the coefficient separation in Step~4 below is an explicit version of this argument. The use of monomial automorphisms in constructing primitive skew Laurent rings over a field is also present in \cite[Example~3.11]{LeroyMatczuk}, which refers to \cite[Proposition~7.13]{Jordan93}. Our aim here is different: to construct, for an arbitrary Noetherian domain, an extension that is primitive on both sides and preserves its entire ideal lattice and ideal products. The choice of denominators will also allow us to describe the nonzero proper factors.

Let $B$ be a right and left Noetherian domain. Put
\[
 A=B[t_1^{\pm1},t_2^{\pm1}],\qquad
 M=\begin{pmatrix}2&1\\1&1\end{pmatrix},
 \qquad t^v=t_1^{v_1}t_2^{v_2}\quad(v\in\mathbb Z^2),
\]
where the Laurent indeterminates are central. Let $T$ be the multiplicative set generated by the images in $A$ of integer Laurent polynomials having a uniquely maximal exponent with coefficient $1$ or $-1$ for some real linear functional on $\mathbb R^2$. Write $L=T^{-1}A$. Define $\sigma$ by $\sigma(b)=b$ for $b\in B$ and $\sigma(t^v)=t^{Mv}$. As proved below, $\sigma$ extends to $L$. For a central indeterminate $z$, define $\tau_v$ on $L[z]$ by fixing $L$ and sending $z$ to $t^vz$. Extend $\sigma$ to fix $z$. Let
\[
 a=1+t_1,\qquad
 \mathcal O=\{t^v(1+t^{M^ne_1}):v\in\mathbb Z^2,\ n\in\mathbb Z\},
 \qquad e_1=(1,0).
\]
Put
\[
 S=\{f\in L[z]: f\text{ is monic and } f(c)\ne0
                      \text{ for every }c\in\mathcal O\}.
\]
All elements of $\mathcal O$ are central in $L$, so these evaluations are ring homomorphisms. We will prove that $C=L[z]S^{-1}=S^{-1}L[z]$ exists and that $\sigma$ and the $\tau_v$ extend to $C$. The relation $\sigma\tau_v\sigma^{-1}=\tau_{Mv}$ defines an action $\alpha$ of
\[
 G=\mathbb Z^2\rtimes_M\mathbb Z,\qquad
 (v,n)(w,m)=(v+M^nw,n+m),
 \qquad \alpha_{(v,n)}=\tau_v\sigma^n
\]
on $C$.

\begin{theorem}\label{thm:arbitrary}
Let $B$ be any right and left Noetherian domain, of arbitrary characteristic. With the notation above, the skew group ring $R=C\rtimes_\alpha G$ is a right and left Noetherian domain containing $B$, and has the following properties.
\begin{enumerate}[label=\textup{(\roman*)}]
\item Extension $I\mapsto IR=RI$ and contraction $J\mapsto J\cap B$ are mutually inverse lattice isomorphisms preserving ideal products. In particular, $H(R)=0$ if and only if $H(B)=0$.
\item An ideal of $B$ is prime (respectively, completely prime) if and only if its extension is prime (respectively, completely prime). In particular, if $B$ is fully prime then so is $R$.
\item With $x=z-a$, the modules $R/xR$ and $R/Rx$ are faithful simple right and left modules, respectively. Their endomorphism rings are $D_L$ and $D_L^{\mathrm{op}}$, respectively, where $D_L=Q_{\mathrm{cl}}(L)$.
\item If $B$ is countable, so is $R$. The characteristics of $B$ and $R$ are equal.
\item For each nonzero proper ideal $I$ of $B$, let
\[
 L_I=T_I^{-1}(B/I)[t_1^{\pm1},t_2^{\pm1}],\qquad
 C_I=L_I[z]\mathcal M_I^{-1},
\]
where $T_I$ is the image of $T$ and $\mathcal M_I$ is the set of all monic polynomials in $L_I[z]$. Then there is a natural isomorphism
\[
 R/IR\cong C_I\rtimes G,
\]
with the induced action of $G$.
\end{enumerate}
\end{theorem}

\begin{proof}
We establish the localizations and ideal correspondence first, including the behavior over factor rings, and then construct the simple modules.

\smallskip
\noindent\emph{Step 1: Central localization and invariant ideals of $L$.}
Each generator of $T$ is central. It remains regular over every nonzero factor ring $B/I$, including when that factor has zero divisors. Indeed, order the exponents by the functional defining the unique extremal exponent, breaking ties by the lexicographic order. This is a translation-invariant total order on $\mathbb Z^2$. In a product of that generator and any nonzero Laurent polynomial, the leading coefficient is the latter's leading coefficient multiplied by $1$ or $-1$. The leading term cannot vanish on either side, even in positive characteristic. Products of such generators are regular as well. The set $T$ is invariant under $\sigma$ and its inverse because $M$ is an invertible integer matrix and the functional can be transported by $M^{-1}$ or $M$. Consequently $L$ is a domain, right and left Noetherian by the Hilbert basis theorem and central localization. Its factor by $IL=LI$ is $L_I$ for each proper ideal $I$ (including $I=0$), and $B/I$ embeds in $L_I$. For distinct $v,w\in\mathbb Z^2$, the elements $t^v-t^w$ are units of $L$, as are $1+t^v$ for $v\ne0$.

We claim that every $\sigma$-invariant ideal $K$ of $L$ is generated by $K\cap B$. For a nonzero element of $K$, clear its central denominator to obtain $f=\sum_{i=1}^r b_i t^{v_i}\in K$, where the $v_i$ are distinct and $b_i\in B$. The elements $\sigma^j(f)$ belong to $K$ for $0\le j<r$. Put $P_{ji}=t^{M^jv_i}$, with these row indices and $1\le i\le r$. The determinant of $P$, computed in the central integer Laurent polynomial ring, has a unique extremal term of coefficient $1$ or $-1$. To see this, take a real row eigenvector $\ell$ of $M$ for $\lambda=(3+\sqrt5)/2$. We may take $\ell=(1,\lambda-2)$; since $\lambda-2$ is irrational, the real numbers $\ell(v_i)$ are pairwise distinct. The weights of the terms in the determinant expansion are
\[
 \sum_{j=0}^{r-1}\lambda^j\ell(v_{\pi(j)}),
\]
where $\pi$ enumerates the permutations of the column indices. Since the weights $\lambda^j$ are strictly increasing, interchanging an inverted pair strictly increases the sum. The uniquely maximizing permutation assigns the $\ell(v_i)$ in increasing order. Thus its exponent cannot cancel with another term. The determinant belongs to $T$ and is invertible in $L$. The inverse matrix has central entries, so the equations for $\sigma^j(f)$ give $b_i\in K\cap B$ for every $i$. Restoring the denominator proves $K=(K\cap B)L$.

\smallskip
\noindent\emph{Step 2: The Ore set and group action.}
The elements of $\mathcal O$ are units in $L$ by Step~1. Their indicated parametrization is injective. In fact, equality of two such Laurent polynomials forces equality of their unordered pairs of exponents (the two exponents of each polynomial are distinct, in every characteristic), and hence $M^ne_1=\pm M^me_1$. The eigenvalues of $M$ are $\lambda$ and $\lambda^{-1}$, neither of which has a nonzero integer power equal to $1$ or $-1$. Therefore $n=m$, and equality of the pairs then gives equality of the translation exponents. Moreover $\mathcal O$ is invariant under $\sigma^{\pm1}$ and under multiplication by $t^v$ for every $v$.

The set $S$ contains $1$ and $z$, is multiplicatively closed by central evaluation and the domain property of $L$, and consists of regular elements. To establish the right Ore condition, let $p\in L[z]$ and $s\in S$. Lemma~\ref{lem:allmonics} supplies a monic polynomial $f$ with $pf\in sL[z]$. If $f(c)=0$ for some $c\in\mathcal O$, write $f=g(z-c)$ with $g$ monic of smaller degree. If $u(z-c)=sh$, evaluating at $c$ gives $s(c)h(c)=0$, whence $h(c)=0$. Thus $h=h_1(z-c)$, and cancelling the regular element $z-c$ gives $u=sh_1$. Applying this to $u=pg$ gives $pg\in sL[z]$. Each removal decreases the degree; after finitely many removals we have a monic $f_0\in S$ with $pf_0\in sL[z]$. The left Ore condition follows in the opposite ring, since the same central evaluations and monic polynomials are used. This proves the denominator-set assertion for $S$. The localization $C$ is a right and left Noetherian domain: every right ideal of $C$ is the extension of its contraction to $L[z]$ by clearing right denominators, and likewise for left ideals.

The automorphism $\sigma$ maps $S$ onto itself, since $\sigma(f)(c)=\sigma(f(\sigma^{-1}(c)))$. If $f\in S$ has degree $d$, then $t^{-vd}\tau_v(f)$ is monic and its evaluations on $\mathcal O$ are nonzero, by invariance of $\mathcal O$ under multiplication by $t^v$. Hence $\tau_v(f)$ is a unit of $C$. The same holds with $-v$ in place of $v$. The stated automorphisms extend to $C$, and their relation holds on $C$ since it holds on $L[z]$ and on inverses.

\smallskip
\noindent\emph{Step 3: The skew group ring.}
Use the convention $R=\bigoplus_{g\in G} C U_g$, with $U_gc=\alpha_g(c)U_g$ and $U_gU_h=U_{gh}$. Equivalently one may use coefficients on the right. The subgroup $\mathbb Z^2$ gives an iterated skew Laurent polynomial ring
\[
 C[U_{(e_1,0)}^{\pm1};\tau_{e_1}]
  [U_{(e_2,0)}^{\pm1};\tau_{e_2}],
 \qquad e_2=(0,1),
\]
where the second automorphism fixes the first Laurent variable. The remaining variable $U_{(0,1)}$ acts on $C$ by $\sigma$ and on $U_{(v,0)}$ by $U_{(Mv,0)}$. This is an automorphism, with inverse induced by $\sigma^{-1}$ and $M^{-1}$, since the relation in Step~2 ensures compatibility with multiplication. Adjoining this third skew Laurent variable gives $R$. Each step preserves the domain property (by the leading coefficient of a product) and the right and left Noetherian conditions (by the skew Hilbert basis theorem and localization; see \cite{GW}). Thus $R$ is a right and left Noetherian domain containing $B$. Countability follows from the finite expressions and fractions used in the construction, and the characteristic is preserved.

\smallskip
\noindent\emph{Step 4: Contraction of ideals.}
Let $J$ be an ideal of $R$ and $K=J\cap C$. For $F=\sum_{v,n}c_{v,n}U_{(v,n)}\in J$, the operation
\[
 F\longmapsto Ft_1-\sigma^m(t_1)F
\]
multiplies the $(v,n)$ coefficient by the central element $\sigma^n(t_1)-\sigma^m(t_1)$. The element vanishes when $n=m$ and is a unit when $n\ne m$, since $M^ne_1\ne M^me_1$. Fix a nonzero coefficient of $F$ indexed by $(v,n)$, and apply the operation once for each of the finitely many other values of the second coordinate in its support. This leaves exactly the terms of second coordinate $n$, multiplied by a common central unit, which can be removed by left multiplication. Next, to this sum apply
\[
 F\longmapsto Fz-t^wzF
\]
once for each remaining first coordinate $w\ne v$. Its effect on the $(u,n)$ coefficient is multiplication by $(t^u-t^w)z$, which is zero for $u=w$ and a central unit of $C$ otherwise. Removing these units gives $c_{v,n}U_{(v,n)}\in J$. Right multiplication by $U_{(v,n)}^{-1}$ gives $c_{v,n}\in K$. This proves $J=KR$. Since each $U_g$ is invertible, $K$ is invariant under $\alpha_g$ for all $g\in G$.

For an element of $K$, clear a right denominator in $S$ to obtain $f=\sum_{i=0}^d a_i z^i\in K$ with $a_i\in L$. Applying $\tau_{e_1}^j$, $0\le j\le d$, gives the matrix of central coefficients $(t_1^{ji})_{0\le j,i\le d}$ on the unknowns $a_i z^i$. Its Vandermonde determinant is $\prod_{0\le i<k\le d}(t_1^k-t_1^i)$, a unit by Step~1 (the empty product is $1$). Hence $a_i z^i\in K$, and $z\in S$ gives $a_i\in K\cap L$. It follows that $K=(K\cap L)C$. The ideal $K\cap L$ is $\sigma$-invariant. Step~1 yields $J=(J\cap B)R$.

\smallskip
\noindent\emph{Step 5: Extension of ideals and exact factor rings.}
Let $I$ be a proper ideal of $B$. The ring $L_I$ is right and left Noetherian and the all-monic localization $C_I$ exists by Lemma~\ref{lem:allmonics}, whether or not $B/I$ is a domain. The natural homomorphism $L[z]\to L_I[z]$ sends elements of $S$ to monic polynomials, so extends to $\theta_I:C\to C_I$. Its kernel is $IC=CI$: a right fraction $ps^{-1}$ maps to zero exactly when the numerator maps to zero, since monic polynomials are regular in $L_I[z]$ and the localization is injective on the polynomial ring. This is exactly the condition that every coefficient of $p$ lies in $IL$. Left fractions give the analogous description. The action extends to $C_I$ by the same automorphisms, since all monics are taken to monics or central-unit multiples of monics, and $\theta_I$ is equivariant. Thus the coefficient homomorphism $R\to C_I\rtimes G$ has kernel $IR=RI$ by the direct-sum normal forms. The inclusion of $B/I$ in the target proves $(IR)\cap B=I$. Along with Step~4 (and the trivial case $I=B$), this gives the lattice isomorphism. Ideal products are preserved, since $RI=IR$ and $RI'=I'R$ give $(IR)(I'R)=(II')R$. Therefore prime ideals correspond. If $B/I$ is a domain the target is a domain by Step~3, and $R/IR$ embeds in it; conversely, if $R/IR$ is a domain, its subring $B/I$ is a domain. This proves (i) and (ii).

For $I\ne0$ we show that $\theta_I$ is surjective. It is already surjective on $L_I[z]$. Let $\bar f$ be a monic polynomial in $L_I[z]$. If its degree is zero, it is $1$, so assume positive degree. Lift it to a monic $f\in L[z]$ of the same degree and choose $0\ne b\in I$. Choose $h\in T$ so that
\[
 hf(z)=\sum_{i=0}^d p_i(t)z^i\in A[z].
\]
For a Laurent polynomial $p$, write $\operatorname{supp}(p)$ for its finite exponent support. Since each $c\in\mathcal O$ is a two-term Laurent polynomial with central coefficients, $c^i$ has at most $i+1$ terms. Hence for every $c\in\mathcal O$,
\[
 |\operatorname{supp}(hf(c))|
 \le N_0:=\sum_{i=0}^d(i+1)|\operatorname{supp}(p_i)|.
\]
The polynomial $hb\in A$ is nonzero. Choose a positive integer $q$ larger than the difference between the largest and smallest first coordinates of exponents in $\operatorname{supp}(hb)$. For
\[
 P(t_1)=\sum_{j=0}^{N_0}t_1^{jq},
\]
the translates of $\operatorname{supp}(hb)$ by $(jq,0)$ are pairwise disjoint. Consequently $hbP(t_1)$ has more than $N_0$ nonzero terms. The polynomial $f'=f+bP(t_1)$ is monic of the same degree, lifts $\bar f$, and $hf'(c)=hf(c)+hbP(t_1)\ne0$ at every $c\in\mathcal O$. Thus $f'\in S$ and $\bar f^{-1}$ is in the image of $\theta_I$. This proves surjectivity. The induced map of skew group rings is now surjective, so its kernel calculated above proves (v). No claim of surjectivity for $I=0$ is needed.

\smallskip
\noindent\emph{Step 6: Evaluation in a division ring.}
By the Ore--Goldie theorem $L$ has a classical division ring of fractions $D_L$. Evaluation at $z=a$ extends to a homomorphism $\theta:C\to D_L$, since $s(a)\ne0$ for every $s\in S$. Its kernel is $xC=Cx$ with $x=z-a$, central in $C$: a numerator vanishes at $a$ exactly when it is a multiple of $z-a$.

We show that $\theta$ is surjective. For $0\ne b\in L$, the polynomial $z-a+b$ is monic, and if it is in $S$ then $b^{-1}$ is in the image. Otherwise $b=a-c$ for some $c\in\mathcal O$, $c\ne a$. In particular $b\in A$. For a nonzero Laurent polynomial $p\in A$ let $w_i(p)$ be the largest minus the smallest $i$th coordinate in its exponent support, for $i=1,2$. Since $B$ is a domain, $w_i(pq)=w_i(p)+w_i(q)$ for nonzero $p,q\in A$: regard the Laurent polynomial in the $i$th variable as having coefficients in the domain of Laurent polynomials in the other variable, and use its highest and lowest coefficients.

Take an integer $N>\max\{w_1(b),w_2(b),0\}$. If $c'\in\mathcal O$ differs from $a$, then $c'-a$ has at least two distinct terms with nonzero coefficients, since each of $c'$ and $a$ has exactly two terms with coefficient $1$ and their supports differ. This is true also in characteristic two. Thus $w_i(c'-a)\ge1$ for some $i$. The equality $(c'-a)^N=-b$ would imply $w_i(b)\ge N$, a contradiction. At $c'=a$ the polynomial $(z-a)^N+b$ evaluates to $b\ne0$. Therefore $(z-a)^N+b$ belongs to $S$, and its inverse has image $b^{-1}$. We have obtained every nonzero element of $L$ inverted in $\theta(C)$, proving $C/xC\cong D_L$.

\smallskip
\noindent\emph{Step 7: Right and left simplicity and faithfulness.}
The right module $V=R/xR$ is nonzero and has the additive decomposition $\bigoplus_{g\in G}D_L U_g$, with the coefficients understood modulo $xC$. For $g=(v,n)$ put
\[
 m_g=\sigma^{-n}(t^v a)=t^{M^{-n}v}(1+t^{M^{-n}e_1}).
\]
These elements of $\mathcal O$ are pairwise distinct by Step~2. On the $g$ component right multiplication by $z-m_h$ multiplies its division-ring coefficient on the right by
\[
 \theta(\alpha_g(z-m_h))=t^v a-\sigma^n(m_h).
\]
It is zero exactly when $g=h$, and otherwise a nonzero element, hence a unit, of $D_L$. For any nonzero element of $V$, choose a component in its finite support, then multiply on the right by $z-m_h$ for each of the other components of the support. Only the chosen component remains and its coefficient is still nonzero. Right multiplication by the inverse of its group element moves it to the identity component. A further right multiplication by an element of $C$ mapping under $\theta$ to the inverse of this coefficient gives $1+xR$. Therefore $V$ is simple.

For the left module $W=R/Rx$ use right coefficients, giving the additive decomposition $\bigoplus_{g\in G}U_g D_L$. Put $m'_g=t^{-v}\sigma^n(a)$ for $g=(v,n)$. These again are pairwise distinct elements of $\mathcal O$. Left multiplication by $z-m'_h$ acts on the $g$ coefficient by left multiplication by
\[
 \theta(\alpha_g^{-1}(z-m'_h))
 =t^{-M^{-n}v}a-\sigma^{-n}(m'_h).
\]
It vanishes precisely when $g=h$. As above, left multiplication by the finitely many separating factors, then by the inverse group element and by a lift in $C$ of the inverse coefficient, gives $1+Rx$. Thus $W$ is simple.

If either module had a nonzero annihilator ideal, Step~4 would give a nonzero $b\in B$ in that ideal. But $b$ acts nontrivially on its cyclic generator because $\theta(b)=b\ne0$. Both modules are therefore faithful.

\smallskip
\noindent\emph{Step 8: Endomorphism rings.}
An endomorphism of $V$ is determined by the image of $1+xR$, which must be annihilated by $x$ on the right. Since $m_e=a$ for the identity $e$ and the $m_g$ are distinct, Step~7 shows that this annihilated subspace is exactly the identity component $D_L$. Every class there has a representative $c\in C$, and left multiplication by $c$ induces an endomorphism because $c$ commutes with $x$. The induced homomorphism $C\to\operatorname{End}_R(V)$ is surjective with kernel $xC$, so this endomorphism ring is $D_L$. The left calculation with the $m'_g$ gives the identity component and right multiplication by $C$ induces the opposite multiplication, giving $\operatorname{End}({}_R W)\cong D_L^{\mathrm{op}}$. This completes the proof.
\end{proof}

\begin{remark}
For a fully prime domain $B$ of characteristic zero, the earlier hypothesis that $B$ is a unital $\mathbb Q$-algebra is automatic. Indeed for every positive integer $n$, the central ideal $nB$ is idempotent (by the ideal-lattice characterization above), so $nB=n^2B$. Cancelling the nonzero element $n1_B$ in the domain yields $1_B=nb$ for some $b\in B$. Every nonzero integer is thus a central unit. Theorem~\ref{thm:arbitrary} covers positive-characteristic fully prime domains as well, and does not require full primeness of the coefficient domain. For example, it applies to $B=\mathbb Z$ and yields a characteristic-zero primitive domain whose ideals are $nR$ ($n\ge0$), and whose factors by $pR$ for primes $p$ are simple domains of characteristic $p$. This example is not fully prime. The differential construction of Theorem~\ref{thm:extension} is shorter in its own setting and gives the coefficient division ring $Q_{\mathrm{cl}}(B)$ for the simple modules; we retain it for Corollary~\ref{cor:newexample}. The proof of Theorem~\ref{thm:arbitrary} uses elementary localization and coefficient calculations and is independent of Kase's construction.
\end{remark}

\subsection{Prescribed finite ideal lattices and a correction of earlier examples}
The finite quotients of Kase's domain also answer the existence question raised in \cite[Section~2, p.~72]{T14}. We record the consequence explicitly, distinguishing it from the primitive extension construction above.

\begin{corollary}\label{cor:finite-existence}
For every nonnegative integer $n$ there exists a countable right and left Noetherian domain $F_n$ over $\mathbb Q$ in which every proper ideal is completely prime, with exactly $n$ nonzero proper two-sided ideals (and hence $n+2$ ideals in total). The ring $F_n$ and every nonzero factor ring of $F_n$ are both right and left primitive.
\end{corollary}
\begin{proof}
Let $B=R_K$ and let $P_j$ be the ideals of Example~\ref{ex:kase}. Set $F_n=B/P_n$. For $n\ge1$, the ideal correspondence gives precisely the ideals
\[
 0\subsetneq P_{n-1}/P_n\subsetneq\cdots\subsetneq
 P_0/P_n\subsetneq F_n.
\]
For $n=0$, $F_0\cong\mathbb Q$. Every $P_n$ is completely prime, so $F_n$ is a domain, and the other proper ideals of $F_n$ are completely prime because the corresponding factors are factors of $B$ by completely prime ideals. Countability and both Noetherian conditions pass to the quotient. Each nonzero factor ring of $F_n$, including $F_n$ itself, is right Noetherian and fully prime with a finite ideal lattice, so Proposition~\ref{prop:semi} gives right and left primitivity.
\end{proof}

The corollary is a direct consequence of Kase's ideal classification and theorem establishing both Noetherian conditions \cite[Theorem~1.1 and Corollaries~7.4 and~8.3]{Kase}, rather than an independent existence construction. Theorem~\ref{thm:extension} can also be applied to each $F_n$ to give a primitive domain extension with the same finite ideal lattice and the explicit faithful simple modules described there.

In contrast, the previously considered recursive Weyl-algebra examples of Hirano \cite[Theorem~2]{Hirano} do not supply these Noetherian examples.

\begin{proposition}\label{prop:hirano-correction}
Let $k$ be a field of characteristic zero, $D=A_1(k)$ the first Weyl algebra, and $x$ its polynomial generator. Let $R_1=k+xD$ and inductively, for $n\ge2$, put
\[
 R_n=k+(xD\otimes_k R_{n-1})
       \subseteq D^{\otimes_k n},
\]
as in Hirano's construction. Then $R_1$ is right and left Noetherian, but $R_n$ is neither right nor left Noetherian for every $n\ge2$.
\end{proposition}
\begin{proof}
The ring $R_1$ is right Noetherian by Blair and Tsutsui \cite[Theorem~4.6]{BT}; for the Noetherian condition on both sides, see Whelan \cite[Example~7.2(A)]{Whelan2}. Fix $n\ge2$ and write $S=R_{n-1}$. The vector space $S$ is infinite-dimensional over $k$: $R_1$ contains the independent powers $x,x^2,\ldots$, and each higher ring contains $xD\otimes_k 1$. Choose linearly independent $s_1,s_2,\ldots$ in $S$.

In $R_n$ let $N_r=x^2D\otimes_k S$ and $U=x\otimes_k S$ (the latter denotes the subspace of tensors $x\otimes s$). The subspace $N_r$ is a right ideal: multiplication on the right by $k$ or by $xD\otimes_k S$ preserves it. Moreover $U(xD\otimes_k S)\subseteq N_r$. Since the nonzero element $x$ is not a unit in $D$ (total degrees of nonzero elements of the Weyl algebra are additive), $x\notin x^2D$: otherwise cancellation would give a one-sided inverse of $x$, hence a two-sided inverse. Tensoring over the field $k$ therefore gives $U\cap N_r=0$. Consequently the right ideals
\[
 N_r+\sum_{j=1}^m k(x\otimes s_j),\qquad m\ge1,
\]
form a strictly ascending infinite chain.

For the left-sided argument use $N_l=xDx\otimes_k S$. This is a left ideal because $(xD)(xDx)\subseteq xDx$, and $(xD\otimes_k S)U\subseteq N_l$. Here $x\notin xDx$, again by cancellation and noninvertibility of $x$. Thus $U\cap N_l=0$, and the left ideals
\[
 N_l+\sum_{j=1}^m k(x\otimes s_j),\qquad m\ge1,
\]
also form a strictly ascending infinite chain. This proves that $R_n$ is neither right nor left Noetherian.
\end{proof}

\noindent\emph{Correction of the 2023 examples.}
The assertions that $R_n$ is right Noetherian in my article \emph{Examples of Fully Prime Rings}, RIMS K\^oky\^uroku No.~2265 (2023), pp.~117--120, in particular p.~119 and the corresponding assertion on p.~117 \cite{Examples}, and in Example~1, p.~89 of \cite{T23}, are withdrawn for $n\ge2$. Hirano's original theorem does not assert that these rings are Noetherian. His ideal classification is unaffected: $R_n$ has precisely $n$ nonzero proper ideals, and its proper ideals are completely prime. The existence of two-sided Noetherian fully prime domains with prescribed finite ideal lattices follows instead from Corollary~\ref{cor:finite-existence}. In particular, the error concerning the right Noetherian condition was in my later descriptions, not in Hirano's construction.

\section{Faithful simple modules and ideal divisibility}
For any fully prime ring $R$, call a right module $M$ \emph{ideal-divisible} if
\[
 MI=M\quad\text{for every nonzero ideal }I\text{ of }R.
\]
Equivalently, every nonzero factor module of $M$ is faithful: if $MI\ne M$ for a nonzero $I$, then $M/MI$ is a nonzero unfaithful factor; the converse is immediate. This is the $I(R)$-anti-torsion condition of Whelan \cite{Whelan,Whelan2}. Write $\D_r$ for this class; the corresponding class of left modules is denoted by $\D_l$. For a simple right module, ideal divisibility is precisely faithfulness.

\begin{theorem}\label{thm:primitive}
Let $R$ be a right Noetherian fully prime ring. The following are equivalent.
\begin{enumerate}[label=\textup{(\roman*)}]
\item $R$ is right primitive.
\item There is a proper right ideal $A$ such that $A+I=R$ for every nonzero ideal $I$ of $R$.
\item $\D_r$ contains a nonzero finitely generated module.
\item There is a finitely generated right module $M$ such that $\{MI:0\ne I\triangleleft R\}$ has a nonzero least member.
\item There exist $a_1,\ldots,a_m\in R$ such that the equation
\[
 a_1x_1+\cdots+a_mx_m=1
\]
has no solution in $R$ but has a solution in every nonzero proper factor $R/I$.
\end{enumerate}
\end{theorem}
\begin{proof}
A faithful simple right module has the form $R/A$ for a maximal right ideal $A$ containing no nonzero ideal. Thus (i) implies (ii). Conversely, if $A$ has the stated property, any maximal right ideal containing $A$ contains no nonzero ideal, proving (i).

A faithful simple module is a nonzero cyclic ideal-divisible module. Conversely, a nonzero finitely generated ideal-divisible module has a maximal submodule, and the resulting simple quotient is still ideal-divisible. This proves the equivalence of (i)--(iii).

Clearly (iii) implies (iv). Suppose that $N=MI_0\ne0$ is the least member in (iv). For any nonzero ideal $I$, Lemma~\ref{lem:products} implies
\[
 NI=M(I_0I)=M(I_0\cap I)=N.
\]
Here the last equality follows because $I_0\cap I\ne0$, $N$ is least, and $NI\subseteq N$. Since $M$ is Noetherian, $N$ is finitely generated. Thus (iii) holds.

Finally, a proper right ideal $A$ is finitely generated, say $A=\sum_i a_iR$. Its properness is equivalent to the nonsolvability of the displayed equation, and $A+I=R$ is equivalent to its solvability modulo $I$. This proves the equivalence with (v).
\end{proof}

The analogous statement holds for left primitivity over left Noetherian rings, with the multiplication in (v) reversed. Theorem~\ref{thm:primitive} does not require the existence of a least nonzero ideal of $R$. Conditions (i)--(iii) are the usual faithful-simple-module and anti-torsion formulations; the minimum-layer and equation formulations are convenient for the arguments below.

\begin{remark}\label{rem:kase}
\textit{Correction of the 2023 proceedings theorem.}
In my article \emph{Right Noetherian ring in which every ideal is prime} \cite{T23}, published in the Proceedings of the 9th Annual Conference of the Exchange of Mathematical Ideas (2023), pp.~87--91, the unnumbered theorem on p.~87 asserted that every nonzero factor ring of a right Noetherian fully prime ring is primitive. In particular it asserted primitivity of the ring itself. The proof sketch on p.~88 makes an unjustified reduction. I withdraw that general theorem. A correction to this article has already been submitted to the proceedings editors.

Example~\ref{ex:kase} is Kase's counterexample to that theorem; its complete ideal classification and both Noetherian conditions are proved in Appendix~\ref{app:kase}. In particular its nonzero proper factor rings are primitive even though the ring itself is not.

Here is the precise issue identified by Kase in \cite[Section~8.1, pp.~14--15, equation~(8.1)]{Kase}. For a ring $B$, let $S(B)$ denote its prime ideals, and call a right $B$-module $S(B)$-injective if every homomorphism from a prime ideal into the module extends to $B$. Define
\[
 \mathcal G=\{J\triangleleft R_K:\text{some right }S(R_K/J)\text{-injective module}
 \text{ is not injective}\}.
\]
The earlier proof starts with nonprimitivity and the existence of such a noninjective module, chooses a maximal member of $\mathcal G$ by the right Noetherian condition, and then passes to its quotient as if both starting hypotheses remained valid. The choice of $\mathcal G$ guarantees only the module-theoretic obstruction, not nonprimitivity.

For completeness, we give Kase's calculation using the properties of $R_K$ in Example~\ref{ex:kase}. For $J=0$ or $J=P_n$ with $n\ge1$, put $B=R_K/J$, $M=P_0/J$ and $X=B/M$. Every proper prime ideal $I$ of $B$ is contained in $M$ and satisfies $I^2=I$. Hence any homomorphism $f:I\to X$ satisfies $f(I)=f(I^2)=f(I)I=0$, so $X$ is $S(B)$-injective. For $0\ne a\in M$, the map $aB\to X$ given by $ab\mapsto b+M$ is well-defined and right linear, because $B$ is a domain. It does not extend to $B$: any homomorphism $g:B\to X$ has $g(a)=g(1)a=0$, whereas the given map sends $a$ to $1+M\ne0$. Thus $X$ is not injective. For $J=P_0$, the quotient is the field $\mathbb Q$; for $J=R_K$ it is the zero ring. Neither has a noninjective unital module. Consequently, as Kase shows,
\[
 \mathcal G=\{0\}\cup\{P_n:n\ge1\},
 \qquad \max\mathcal G=P_1.
\]
Yet $R_K/P_1$ is already primitive on both sides. This demonstrates why the reduction in the earlier proof is invalid. The nonprimitive example by itself does not decide whether primitivity forces a nonzero heart. Corollary~\ref{cor:newexample} answers this distinct question negatively by an extension of that coefficient ring.
\end{remark}

\section{A radical associated with all nonzero ideals}
In this section $R$ is fully prime. Define, for any right module $M$,
\[
 D_r(M)=\sum\{N\subseteq M:N\in\D_r\}.
\]
For left modules write $D_l(M)$ for the analogous construction.

\begin{lemma}\label{lem:radical}
The class $\D_r$ is closed under sums, factor modules and extensions. The assignment $D_r$ is a subfunctor of the identity and satisfies
\[
 D_r(D_r(M))=D_r(M),\qquad D_r(M/D_r(M))=0.
\]
Furthermore $D_r(R_R)=H(R)$.
\end{lemma}
\begin{proof}
Closure under sums and factor modules follows directly from the definition. If $L\subseteq M$ and both $L$ and $M/L$ are in $\D_r$, then for every nonzero ideal $I$,
\[
 M=MI+L=MI,
\]
since $L=LI\subseteq MI$. This proves extension closure. In particular, $(\D_r,\{M:D_r(M)=0\})$ is a torsion theory, with the indicated torsion radical; the equalities also follow directly from the closure properties. Every ideal-divisible submodule of $R_R$ is contained in $I$ for all nonzero ideals $I$, hence is contained in $H(R)$. Since $H(R)I=H(R)$ for each nonzero $I$ by Lemma~\ref{lem:products}, the reverse inclusion holds.
\end{proof}

\begin{proposition}\label{prop:fg}
If $R$ is right Noetherian and fully prime, then $R$ is right primitive if and only if $D_r(M)\ne0$ for some finitely generated right module $M$.
\end{proposition}
\begin{proof}
In one direction a faithful simple module $S$ satisfies $D_r(S)=S\ne0$. In the other direction $D_r(M)$ is finitely generated because $M$ is Noetherian. Apply Theorem~\ref{thm:primitive}.
\end{proof}

\begin{lemma}\label{lem:positive}
If $H(R)\ne0$, then $D_r(M)=MH(R)$ for every right module $M$, and $D_l(N)=H(R)N$ for every left module $N$.
\end{lemma}
\begin{proof}
Put $H=H(R)$. For each nonzero ideal $I$, $HI=IH=H$. Hence $MH$ and $HN$ are ideal-divisible. Conversely, $L\in\D_r$ implies $L=LH$, and the corresponding left assertion holds as well.
\end{proof}

\begin{theorem}\label{thm:fg}
Let $R$ be right Noetherian and fully prime. The following are equivalent.
\begin{enumerate}[label=\textup{(\roman*)}]
\item Either $H(R)\ne0$ or $R$ is not right primitive.
\item $D_r(M)=MH(R)$ for all finitely generated right modules $M$.
\item $D_r$ preserves epimorphisms between finitely generated right modules.
\item For every right ideal $A$ of $R$,
\[
 D_r(R/A)=(H(R)+A)/A.
\]
\end{enumerate}
\end{theorem}
\begin{proof}
Suppose (i) holds. If $H(R)\ne0$, apply Lemma~\ref{lem:positive}. Otherwise Proposition~\ref{prop:fg} shows that $D_r(M)=0$ on all finitely generated right modules, giving (ii) in either case. The functor $M\mapsto MH(R)$ preserves epimorphisms, so (ii) implies (iii). Applying (iii) to the natural map $R\to R/A$ and using Lemma~\ref{lem:radical} gives (iv). If (iv) holds and $R$ is right primitive, a faithful simple module $R/A$ satisfies $D_r(R/A)=R/A\ne0$. It follows that $H(R)\ne0$.
\end{proof}

For the ring of Corollary~\ref{cor:newexample}, let $V=R/xR$ be the faithful simple right module of Theorem~\ref{thm:extension}. Then $D_r(R_R)=0$ but $D_r(V)=V\ne0$. Thus the actual epimorphism $R\twoheadrightarrow V$ witnesses failure of preservation of epimorphisms even between finitely generated modules. In contrast, for the nonprimitive ring of Example~\ref{ex:kase}, the corresponding radical vanishes on all finitely generated modules. The behavior of $D_r$ on arbitrary modules is more restrictive, as we show next.

\section{Characterizations of a least nonzero ideal}
We use the classical quotient ring $Q=Q_{\mathrm{cl}}(R)$ of a right and left Goldie fully prime ring $R$. This includes the right and left Noetherian case. Since each nonzero ideal contains a regular element of $R$, we have $QI=IQ=Q$ for every nonzero ideal $I$. This yields a nonzero ideal-divisible module on either side even when $H(R)=0$.

\begin{lemma}\label{lem:free}
If $H(R)=0$, no nonzero free right module, or submodule of such a module, is ideal-divisible. The analogous assertion holds on the left.
\end{lemma}
\begin{proof}
Let $F=R^{(X)}$. If $N\subseteq F$ is ideal-divisible, its image under every coordinate projection $F\to R$ is ideal-divisible. By Lemma~\ref{lem:radical}, the image is contained in $H(R)=0$. Thus $N=0$.
\end{proof}

\begin{theorem}\label{thm:main}
Let $R$ be right and left Goldie and fully prime. The following conditions are equivalent.
\begin{enumerate}[label=\textup{(\roman*)}]
\item $H(R)\ne0$.
\item $D_r(M)=MH(R)$ for every right $R$-module $M$.
\item $D_r$ preserves all epimorphisms.
\item $D_r$ commutes with directed unions of submodules.
\item $D_l$ commutes with directed unions of submodules.
\end{enumerate}
If $R$ is also semiprimitive (in particular, if it is Noetherian on at least one side), each condition implies both right and left primitivity.
\end{theorem}
\begin{proof}
By Lemma~\ref{lem:positive}, (i) implies (ii), (iv), and (v). Condition (ii) immediately implies (iii).

Suppose $H(R)=0$. By Lemma~\ref{lem:free}, $D_r(F)=0$ for every free right module $F$. Choose an epimorphism from a free right module onto $Q_R$. Since $D_r(Q_R)=Q\ne0$, condition (iii) fails.

For (iv), let $N$ be a finitely generated right submodule of $Q_R$. Express a finite generating set using left fractions. By the left Ore condition there is a common regular left denominator $c\in R$ for these generators, so $cN\subseteq R$. Multiplication by $c$ is an injective right module map from $N$ to $R$. Hence $D_r(N)=0$ by Lemma~\ref{lem:radical}. Since $Q_R$ is the directed union of its finitely generated right submodules and $D_r(Q_R)=Q$, condition (iv) fails. The symmetric argument using right denominators shows that (v) fails. Thus each of (iii)--(v) implies (i).

The final assertion follows from Proposition~\ref{prop:semi} under the additional semiprimitivity hypothesis.
\end{proof}

\begin{remark}
Theorem~\ref{thm:main} characterizes $H(R)\ne0$, not primitivity. All five conditions fail for the primitive ring of Corollary~\ref{cor:newexample}; in particular neither radical commutes with directed unions of submodules. This illustrates why ideal divisibility of a faithful simple module does not imply even preservation of quotients of finitely generated free modules.
\end{remark}

\section{Trace ideals, TTF theories and projective modules}
For a projective right module $P$, its trace ideal is
\[
 \Tr(P)=\sum_{f\in\Hom_R(P,R)} f(P).
\]
In general a trace ideal of a projective module is idempotent; the trace construction and the following realization result are standard. Whitehead's trace ideal theorem \cite[Corollary~2.7]{Whitehead} states that every idempotent ideal which is finitely generated as a left ideal is the trace of a countably generated projective right module. We use the theorem on both sides, without asserting that the projective module can be chosen finitely generated (see also \cite{HP}).

\begin{proposition}\label{prop:trace}
Let $R$ be right and left Noetherian and fully prime. Every ideal $I$ of $R$ is the trace of a countably generated projective right module $P_I$ and of a countably generated projective left module. For every right module $M$,
\[
 \sum_{g\in\Hom_R(P_I,M)}g(P_I)=MI.
\]
Consequently
\[
 \Gen(P_I)=\{M:MI=M\},\qquad
 \{M:\Hom_R(P_I,M)=0\}=\{M:MI=0\},
\]
where $\Gen(P_I)$ consists of factor modules of direct sums of copies of $P_I$.
\end{proposition}
\begin{proof}
By Lemma~\ref{lem:products}, $I^2=I$. The left Noetherian condition and Whitehead's theorem give $P_I$; the opposite ring supplies the left module. For a projective module, the dual basis property expresses every $p\in P_I$ as a finite sum $p=\sum_j p_j f_j(p)$ with $f_j\in\Hom_R(P_I,R)$. Therefore $g(p)=\sum_j g(p_j) f_j(p)\in MI$ for each $g$. Conversely, for $m\in M$ and $f\in\Hom_R(P_I,R)$, the map $p\mapsto mf(p)$ is a module homomorphism. Its images generate $MI$ as $m,f$ vary. The asserted identities follow.
\end{proof}

Recall the correspondence of Jans \cite{Jans} between idempotent ideals and torsion-torsionfree (TTF) triples in the category of right modules. For an ideal $I$ in a fully prime ring the triple is
\[
 \begin{aligned}
 \C_I&=\{M:MI=M\},\\
 \K_I&=\{M:MI=0\},\\
 \F_I&=\{M: \ann_M(I)=0\},
 \end{aligned}
\]
where $\ann_M(I)=\{m\in M:mI=0\}$. Indeed, $(\C_I,\K_I)$ and $(\K_I,\F_I)$ are torsion theories with torsion radicals $M\mapsto MI$ and $M\mapsto\ann_M(I)$, respectively. For the second one, $mI\subseteq\ann_M(I)$ implies $mI^2=0$, and hence $mI=0$, so $M/\ann_M(I)$ is in $\F_I$. The first one follows from $I^2=I$ and $(M/MI)I=0$. The middle classes are linearly ordered by reverse inclusion of their corresponding ideals.

\begin{corollary}\label{cor:projectiveprimitive}
Let $R$ be right and left Noetherian and fully prime. Then $R$ is right primitive if and only if there exists a simple right module $S$ that is a factor module of $P_I$ for every nonzero ideal $I$, where $P_I$ is chosen as in Proposition~\ref{prop:trace}.
\end{corollary}
\begin{proof}
A simple right module is faithful if and only if $SI=S$ for all nonzero ideals $I$. By Proposition~\ref{prop:trace}, this is equivalent to $\Hom_R(P_I,S)\ne0$ for every such $I$. Every nonzero map to $S$ is surjective.
\end{proof}

The intersection of the first torsion classes of the TTF triples is exactly the class $\D_r$:
\[
 \D_r=\bigcap_{0\ne I\triangleleft R}\C_I.
\]
Although each class in this intersection has a countably generated projective generator, the same need not hold for the intersection. An additional perspective comes from P\v{r}íhoda's work on fair-sized projective modules \cite{Prihoda}, where stabilization of certain descending chains of ideals is an important hypothesis. In the fully prime case, $I_{n+1}I_n=I_{n+1}$ holds for every descending chain of ideals, by Lemma~\ref{lem:products}. The requirement that all such chains stabilize is therefore precisely the descending chain condition on ideals. It cannot be inferred from the Noetherian conditions alone, as the counterexample in Remark~\ref{rem:kase} illustrates.

\begin{theorem}\label{thm:projective}
Let $R$ be right and left Noetherian and fully prime. The following are equivalent.
\begin{enumerate}[label=\textup{(\roman*)}]
\item $H(R)\ne0$.
\item $\D_r$ contains a nonzero projective right module.
\item $\D_r=\Gen(P)$ for a countably generated projective right module $P$.
\item $\D_l$ contains a nonzero projective left module.
\item $\D_r$ is the first class of a TTF triple.
\end{enumerate}
\end{theorem}
\begin{proof}
If $H(R)\ne0$, then $\D_r=\C_{H(R)}=\Gen(P_{H(R)})$ by Proposition~\ref{prop:trace}. This proves (iii); since $\D_r$ contains $Q_{\mathrm{cl}}(R)\ne0$, the generator $P_{H(R)}$ is nonzero and itself belongs to $\D_r$, proving (ii). Also $\D_r=\C_{H(R)}$ is the first class of a TTF triple, giving (v). The corresponding left statement proves (iv). If $H(R)=0$, every projective module is a submodule of a free module, so Lemma~\ref{lem:free} proves that both (ii) and (iv) fail. Finally, if (v) holds, Jans's correspondence gives $\D_r=\C_J$ for an idempotent ideal $J$. The first torsion radical of this triple has value $J$ on $R_R$, so Lemma~\ref{lem:radical} gives $J=H(R)$. Since $Q_{\mathrm{cl}}(R)\in\D_r$ is nonzero, $J\ne0$.
\end{proof}

In Corollary~\ref{cor:newexample}, $R/xR$ is a common simple quotient of all the $P_I$ for $I\ne0$, by Corollary~\ref{cor:projectiveprimitive}, but no nonzero projective right module belongs to $\D_r$. Thus the various projective modules realizing the individual trace ideals cannot be replaced by a single nonzero projective generator of the intersection. The analogous statement holds on the left.

We next consider the hereditary torsion theory associated with the annihilation of individual elements by nonzero ideals. Define
\[
 \T_r=\{M: \text{for each }m\in M\text{ there exists }
         0\ne I\triangleleft R\text{ such that }mI=0\}.
\]
In general this is different from the union of the middle classes $\K_I$ over nonzero ideals: an entire module need not be annihilated by a single nonzero ideal.

\begin{theorem}\label{thm:torsion}
Let $R$ be fully prime. Statement (i) assumes in addition that $R$ is right Noetherian; statements (ii)--(v) require no Noetherian condition.
\begin{enumerate}[label=\textup{(\roman*)}]
\item If $R$ is right Noetherian, $\T_r$ is the smallest hereditary torsion class containing all the classes $\K_I$ with $I\ne0$.
\item A finitely generated right module belongs to $\T_r$ if and only if it belongs to $\K_I$ for some nonzero ideal $I$.
\item The smallest TTF middle class containing $\T_r$ is $\K_{H(R)}$.
\item The class $\T_r$ is itself a TTF middle class if and only if $H(R)\ne0$.
\item The union $\mathcal A=\bigcup_{I\ne0}\K_I$ is a hereditary torsion class if and only if $H(R)\ne0$. In that case $\mathcal A=\T_r=\K_{H(R)}$.
\end{enumerate}
\end{theorem}
\begin{proof}
For (i), assume that $R$ is right Noetherian. Submodules and factor modules of modules in $\T_r$ belong to $\T_r$. Finite intersections of nonzero ideals are nonzero, so $\T_r$ is closed under arbitrary direct sums. For extension closure, let $L\subseteq M$ with $L,M/L\in\T_r$. Given $m\in M$, choose $0\ne I\triangleleft R$ such that $mI\subseteq L$. Write $I=\sum_{j=1}^s a_jR$ and choose nonzero ideals $J_j$ such that $ma_jJ_j=0$. With $J=\bigcap_j J_j\ne0$, the fact that $J$ is a two-sided ideal gives $mIJ=0$. Since $IJ\ne0$, $m$ is torsion. This proves extension closure and hence the hereditary torsion class assertion. Each module in $\T_r$ is a sum of cyclic submodules in the indicated middle classes, which gives minimality.

For (ii), intersect finitely many nonzero ideals that annihilate the generators; because they are ideals this intersection annihilates the entire module. The converse is immediate.

Every TTF middle class has the form $\K_L$ for an idempotent ideal $L$, by Jans's correspondence. Then $\K_I\subseteq\K_L$ if and only if $L\subseteq I$, as can be seen by evaluating on $R/I$. Thus any TTF middle class containing $\T_r$ contains $\K_{H(R)}$. Since each element of a torsion module is annihilated by an ideal containing $H(R)$, $\T_r\subseteq\K_{H(R)}$, proving (iii).

If $H(R)\ne0$, the two classes are equal. If $H(R)=0$, their equality would imply $R_R\in\T_r$, which is impossible since $1$ is not annihilated by any nonzero ideal. This proves (iv).

If $H(R)\ne0$, its middle class $\K_{H(R)}$ occurs in the union, so (v) follows in this case. Conversely, if $H(R)=0$, every summand of
\[
 M=\bigoplus_{0\ne I\triangleleft R}R/I
\]
lies in $\mathcal A$, whereas $MI=0$ for no nonzero ideal $I$: indeed $\ann_R(M)=\bigcap_{0\ne I\triangleleft R}I=0$. Hence $M\notin\mathcal A$, which shows failure of closure under arbitrary direct sums. This proves (v).
\end{proof}

\begin{remark}
\textit{Correction of the 2014 RIMS article.}
Theorem~\ref{thm:torsion} explicitly corrects the assertion in my article \emph{The structure of fully prime rings under ascending chain conditions}, published in RIMS K\^oky\^uroku No.~1915 (2014), pp.~69--73, Section~2, p.~72 \cite{T14}, that the union $\mathcal A$ is a hereditary torsion class for a fully prime ring. The assertion was incorrect: linear ordering of the classes does not guarantee closure under arbitrary direct sums. The example used in the proof of (v) exhibits the precise failure whenever $H(R)=0$. The corrected hereditary torsion class, under the right Noetherian assumption, is $\T_r$, which permits the annihilating ideal to depend on the individual element of a module. The earlier formula for the smallest TTF middle class containing $\mathcal A$, namely $\K_{H(R)}$, does remain valid, independently of the erroneous hereditary-torsion assertion, by the idempotent-ideal correspondence. The union and the corrected hereditary class agree on finitely generated modules; they agree on all modules precisely when $H(R)\ne0$. The same page suggested, but did not prove, that semiprimitivity might imply primitivity for fully prime rings. Kase's Noetherian example \cite{Kase} disproves this suggestion, and Corollary~\ref{cor:newexample} shows that the same torsion-class obstruction can occur for a primitive Noetherian fully prime ring.
\end{remark}

\section{Ideal topology and countable reduction}
We use the family of nonzero ideals as a basis of neighborhoods of zero. For a right ideal $A$, its closure in this topology is
\[
 \overline A=\bigcap_{0\ne I\triangleleft R}(A+I).
\]
The same definition applies to left ideals. By Theorem~\ref{thm:primitive}, a fully prime ring is right primitive precisely when it has a proper dense right ideal.

\begin{proposition}\label{prop:topology}
Let $R$ be right Noetherian and fully prime. The identity
\[
 \overline A=A+H(R)
\]
holds for every maximal right ideal $A$ if and only if either $H(R)\ne0$ or $R$ is not right primitive.
\end{proposition}
\begin{proof}
If $H(R)\ne0$, it is the least nonzero ideal and occurs in the intersection defining $\overline A$, so the identity holds. If $H(R)=0$ and $R$ is not right primitive, each maximal right ideal contains a nonzero ideal, hence is closed. Conversely, when $R$ is right primitive and $H(R)=0$, a core-free maximal right ideal has closure $R$, whereas $A+H(R)=A\ne R$. In particular the identity fails for $A=xR$ in Corollary~\ref{cor:newexample}.
\end{proof}

The following useful sufficient condition for closedness abstracts the finite-support aspect of Kase's construction.

\begin{proposition}\label{prop:trunc}
Let $R$ be fully prime. Suppose that for every finite subset $E\subseteq R$ there exists a unital endomorphism $\pi:R\to R$ with $\pi(e)=e$ for all $e\in E$ and $\ker\pi\ne0$. Then every finitely generated right or left ideal of $R$ is closed. In particular, if $R$ is right and left Noetherian, it is neither right nor left primitive.
\end{proposition}
\begin{proof}
Let $A=\sum_{j=1}^s a_jR$ and $x\in\overline A$. Choose $\pi$ fixing $x,a_1,\ldots,a_s$. Since the kernel of $\pi$ is a nonzero ideal, $x=\sum_j a_jr_j+k$ for some $k\in\ker\pi$. Applying $\pi$ gives $x=\sum_j a_j\pi(r_j)\in A$. Thus $A=\overline A$. The left-sided proof is identical with the order of multiplication reversed. If $R$ is Noetherian on both sides, no proper one-sided ideal can be dense.
\end{proof}

The finite truncation maps in Example~\ref{ex:kase} exhibit precisely this condition (cf. \cite[Lemma~8.1]{Kase}). Proposition~\ref{prop:trunc} explains the topological obstruction without presupposing that every Noetherian fully prime ring has such maps.

Although Corollary~\ref{cor:newexample} already supplies a countable example, a reflection argument is useful independently of the construction and applies to the remaining question about factor rings. Selecting a countable family of ideals arbitrarily need not preserve the existence of a faithful simple module. The method of adjoining witnesses successively is familiar from the proof of the downward L\"owenheim--Skolem theorem (see \cite{Hodges}); for applications of elementary subrings to commutative Noetherian rings, see Kearnes and Oman \cite[Remark~2.3]{KearnesOman} and Lyu \cite[Lemma~2 and Theorem~4]{Lyu}. The proof below is given directly in ring-theoretic terms; it reflects finite systems of equations and makes the additional choices needed to retain the relevant ideal-theoretic and primitivity properties.

\begin{theorem}\label{thm:countable}
Suppose there exists a right and left Noetherian fully prime ring $R$ with infinitely many ideals that is right primitive. Then there exists a countable right and left Noetherian fully prime ring $T$ with countably infinitely many ideals that is right primitive. If $H(R)=0$, the ring $T$ may be chosen with $H(T)=0$. If $R$ is also left primitive, $T$ may be chosen to be both right and left primitive. There are symmetric assertions starting with left primitivity.
\end{theorem}
\begin{proof}
Since $R$ is right Noetherian, its linearly ordered set of ideals satisfies the ascending chain condition. An infinite such set has an infinite strictly descending sequence of nonzero ideals; choose
\[
 I_1\supsetneq I_2\supsetneq\cdots,
 \qquad b_n\in I_n\setminus I_{n+1}.
\]
By Theorem~\ref{thm:primitive}, choose a proper right ideal $A=\sum_{j=1}^m a_jR$ such that $A+I=R$ for every nonzero ideal $I$. In the case of left primitivity include the analogous finite set of left ideal generators.

Let $T_0$ be the unital subring generated by these elements and the $b_n$. It is countable. Given a countable unital subring $T_k$, there are only countably many finite systems of ring equations with coefficients in $T_k$. For each system solvable in $R$, select one solution in $R$ and adjoin its entries to obtain a countable enlargement. If $H(R)=0$, also select, for every nonzero $a\in T_k$, a nonzero $b\in R$ such that $a\notin RbR$ (choose a nonzero ideal not containing $a$, and a nonzero member of that ideal), and adjoin all these elements. Let $T_{k+1}$ be the unital subring generated by these choices. Put $T=\bigcup_{k\ge0} T_k$. Then $T$ is countable and has the property
\[
 \tag{E}
 \begin{gathered}
 \text{Every finite system of ring equations over }T\\
 \text{that is solvable in }R\text{ has a solution in }T.
 \end{gathered}
\]
Indeed all coefficients of a given finite system occur in some $T_k$.

First, $T$ is right Noetherian. Otherwise choose a sequence $t_1,t_2,\ldots$ in $T$ with $t_{n+1}\notin\sum_{j=1}^n t_jT$. Property (E) implies that $t_{n+1}\notin\sum_{j=1}^n t_jR$, contradicting the right Noetherian condition on $R$. The left argument is symmetric.

Next, if $a,b\in T$, the two ideals $RaR$ and $RbR$ are comparable. For example, if $a\in RbR$, an equation expressing $a$ as a finite sum of products $u b v$ has a solution in $R$, hence in $T$. Thus $TaT$ and $TbT$ are comparable. This implies comparability of arbitrary ideals of $T$: otherwise choose elements in their respective set differences. For $a\in T$, Lemma~\ref{lem:products} gives $a\in(RaR)^2$. Reflecting a finite expression of the form $a=\sum_i u_i a v_i a w_i$ into $T$ shows $a\in(TaT)^2$. Every ideal of $T$ is therefore idempotent. By Lemma~\ref{lem:products}, $T$ is fully prime.

Put $A_T=\sum_j a_jT$. It is proper since $A_T\subseteq A$. For each nonzero $b\in T$ we have $A+RbR=R$, so a finite equation
\[
 1=\sum_j a_jx_j+\sum_i u_i b v_i
\]
is solvable in $R$. Reflect it into $T$ to obtain $A_T+TbT=T$. Thus $A_T+I=T$ for every nonzero ideal $I$ of $T$, proving right primitivity. Left primitivity is preserved by the symmetric equations.

The ideals $Tb_nT$ form a strictly descending sequence. In fact $b_{n+1}\in I_{n+1}$, whereas $b_n\notin I_{n+1}$, so $b_n\notin Tb_{n+1}T$; comparability yields the strict inclusion. There are at most countably many ideals of $T$, since every right ideal of $T$ is finitely generated and $T$ is countable. Lastly, if $H(R)=0$, for each nonzero $a\in T$ our construction supplies a nonzero $b\in T$ with $a\notin RbR$, hence $a\notin TbT$. This gives $H(T)=0$.
\end{proof}

\begin{corollary}\label{cor:countable}
Each of the following statements, considered within right and left Noetherian fully prime rings, holds in general if and only if it holds for countable rings:
\begin{enumerate}[label=\textup{(\roman*)}]
\item right primitivity implies $H(R)\ne0$;
\item every ring with infinitely many ideals fails to be right primitive.
\end{enumerate}
The analogous left and two-sided primitivity statements also hold.
\end{corollary}
\begin{proof}
A counterexample to (i) has infinitely many ideals, since a finite chain necessarily has a least nonzero ideal. Apply Theorem~\ref{thm:countable} with the extra condition $H(T)=0$. A counterexample to (ii) reduces directly to the countable case. The reverse implications are immediate.
\end{proof}

The two statements in Corollary~\ref{cor:countable} are now known to be false by Corollary~\ref{cor:newexample}; the reduction is included to record the general preservation property, not as a further unresolved existence problem. Countably many ideals can have a more complicated order type than the descending sequence in the example.

The preceding theorem can also be used for the question about primitivity of factor rings. For this purpose it is necessary to preserve nonprimitivity in a specified quotient, rather than only primitivity of the ambient ring.

\begin{proposition}\label{prop:quotientreduction}
Suppose $R$ is right and left Noetherian and fully prime, and $R$ is right primitive but $R/P$ is not right primitive for some proper ideal $P$. Then there is a countable right and left Noetherian fully prime right primitive ring $T$ with a nonzero proper ideal $P_T$ such that $T/P_T$ is not right primitive. The left analogue holds.
\end{proposition}
\begin{proof}
Necessarily $P\ne0$, and the ideal lattice is infinite by Proposition~\ref{prop:semi}. Start the construction in Theorem~\ref{thm:countable} with the generators of a faithful-simple-module witness and a fixed nonzero element of $P$. At every stage, in addition to the witnesses for (E), choose witnesses in $R$ to each finite system of equations modulo $P$ with coefficients in the current countable subring that is solvable in $R/P$, and adjoin representatives of their solutions. This gives the additional reflection property
\[
 \tag{E$_P$}
 \begin{gathered}
 \text{Every finite system of equations over }T\\
 \text{solvable modulo }P\text{ is solvable modulo }P_T=T\cap P.
 \end{gathered}
\]
More precisely the coefficients are mapped into the respective quotients; the chosen representatives satisfy each equation modulo $P$, and all evaluated differences lie in $T\cap P$.

For each finite tuple $a_1,\ldots,a_m$ in a stage for which $A+P\ne R$, with $A=\sum_i a_iR$, nonprimitivity of $R/P$ and Theorem~\ref{thm:primitive} supply $b\notin P$ such that $A+RbR+P\ne R$. Adjoin one such $b$ for every such tuple, including the zero tuple if needed. All additions remain countable. The proof of Theorem~\ref{thm:countable} using (E) still gives a fully prime, right and left Noetherian, right primitive ring $T$, and $P_T$ is nonzero and proper by construction.

Every proper right ideal of $T/P_T$ has a finite set of generators, represented by elements $a_1,\ldots,a_m\in T$. By (E$_P$), $\sum_i a_iR+P$ is proper, for otherwise the reflected equation for $1$ would show that this right ideal of $T/P_T$ is not proper. At a sufficiently late stage we adjoined a witness $b\in T\setminus P_T$ with $\sum_i a_iR+RbR+P\ne R$. Consequently $\sum_i a_iT+TbT+P_T\ne T$. The ideal $(TbT+P_T)/P_T$ is nonzero, so no proper right ideal of $T/P_T$ satisfies the criterion of Theorem~\ref{thm:primitive}. Hence this factor is not right primitive.
\end{proof}

\section{Factor rings and the structure of the prime spectrum}
There is a further distinction between primitivity of a ring and that of all its nonzero factor rings. Proposition~\ref{prop:semi} shows that all nonzero factors of a one-sided Noetherian fully prime ring are semiprimitive. Consequently every prime ideal is the intersection of the right primitive ideals containing it, and also of the left primitive ideals containing it. Our focus here is the local closedness of points in the prime spectrum and its relation to the order structure of the ideal lattice. The chain of ideals in a Noetherian fully prime ring is well ordered by reverse inclusion. Thus it can be indexed by an ordinal $\lambda$ as
\[
 R=I_0\supsetneq I_1\supsetneq\cdots\supsetneq I_\lambda=0,
\]
where $I_\alpha\supsetneq I_\beta$ whenever $\alpha<\beta\le\lambda$. At every nonzero limit ordinal $\beta\le\lambda$,
\[
 I_\beta=\bigcap_{\alpha<\beta} I_\alpha.
\]
To see this, note that the intersection is itself a member of the chain and must be the first member following all those indexed by $\alpha<\beta$.

\begin{proposition}\label{prop:spec}
Let $R$ be right and left Noetherian and fully prime, with its ideals indexed as above. For $0<\beta\le\lambda$, the following conditions are equivalent:
\begin{enumerate}[label=\textup{(\roman*)}]
\item $H(R/I_\beta)\ne0$;
\item $\beta$ is a successor ordinal;
\item $I_\beta$ is locally closed in $\Spec R$ with the Zariski topology.
\end{enumerate}
If these conditions hold, $R/I_\beta$ is right and left primitive.
\end{proposition}
\begin{proof}
The intersection defining $H(R/I_\beta)$ is $(\bigcap_{\alpha<\beta} I_\alpha)/I_\beta$. If $\beta=\gamma+1$, this is $I_\gamma/I_\beta\ne0$; if $\beta$ is a limit, it is zero. This proves the first equivalence.

For a prime ideal $P$, its singleton is locally closed if and only if it is open in its closure $V(P)$. Since $V(P)$ consists of the prime ideals containing $P$, the singleton is open in $V(P)$ exactly when there is an ideal $J\not\subseteq P$ contained in every prime ideal strictly containing $P$. This is equivalent to
\[
 \bigcap_{\substack{Q\in\operatorname{Spec}R\\ P\subsetneq Q}}Q\ne P,
\]
with empty intersection interpreted as $R$. Every proper ideal is prime, so the intersection is precisely the ideal above $P$ that defines $H(R/P)$. This proves the second equivalence. Apply Proposition~\ref{prop:semi} to $R/I_\beta$.
\end{proof}

\begin{corollary}\label{cor:finite}
For a right and left Noetherian fully prime ring the following conditions are equivalent: the ring has finitely many ideals; $H(R/P)\ne0$ for every proper ideal $P$; every prime ideal is locally closed. The first equivalence also follows from Whelan \cite[Theorem~4.1]{Whelan2}.
\end{corollary}
\begin{proof}
Use Proposition~\ref{prop:spec}: every nonzero ordinal up to and including $\lambda$ is a successor if and only if $\lambda$ is finite.
\end{proof}

For the class of right and left Noetherian fully prime rings, consider the following assertions:
\begin{enumerate}[label=\textup{(\Alph*)}]
\item Right primitivity implies $H(R)\ne0$.
\item Right primitivity implies that every nonzero factor ring is right primitive.
\item Right primitivity implies that the ring has finitely many ideals.
\end{enumerate}

\begin{proposition}\label{prop:three}
Assertion \textup{(C)} is equivalent to the conjunction of assertions \textup{(A)} and \textup{(B)}, regarded as universal assertions about the indicated class of rings.
\end{proposition}
\begin{proof}
If (C) holds, every right primitive ring in the class has finitely many ideals, so it and all its nonzero factors have a least nonzero ideal. Proposition~\ref{prop:semi} yields both (A) and (B). Conversely, given (A) and (B), let $R$ be right primitive. Its nonzero factors are right primitive by (B), so applying (A) to these factors gives $H(R/P)\ne0$ for every proper ideal $P$. Corollary~\ref{cor:finite} then gives (C).
\end{proof}

By Corollary~\ref{cor:newexample}, (A) and (C) are both false. This does not settle (B): the example actually has primitive nonzero factors. Theorems~\ref{thm:extension}(v) and~\ref{thm:arbitrary}(v) supply explicit descriptions of the nonzero proper quotients in the two constructions, but all-monic localization makes the respective element $x$ in (iii) invertible and hence no longer permits the displayed faithful-simple-module construction. The logical equivalence above does not allow the truth or falsity of (B) to be inferred from the failures of (A) and (C). Proposition~\ref{prop:quotientreduction} shows that it suffices to study (B) for countable rings. In the new example, zero is primitive on both sides but is not locally closed in the prime spectrum. This gives a failure of the primitive-to-locally-closed implication within fully prime Noetherian domains. We refer to the corresponding implication of the Dixmier--Moeglin equivalence; we do not assert that the example is affine over its base field or make a claim about the rationality of zero.

\section{A primitive Goldie fully prime ring with infinitely many ideals}\label{sec:goldie}
The Noetherian example satisfies the ascending chain condition on ideals, but not the descending chain condition, and has zero heart. For comparison we record a different phenomenon: a primitive ring with infinitely many ideals, with the descending but not the ascending chain condition on ideals, and with nonzero heart. It is Goldie on both sides but Noetherian on neither side. The construction starts with the chain domains of Mazurek and Roszkowska \cite{MR}, which also underlie the author's earlier nonprimitive examples (see \cite[Example~3]{T23}, \cite[p.~118]{Examples}, and \cite[Example~2]{OneSide}); the Weyl extension here serves a different purpose.

\begin{lemma}\label{lem:chain}
There exists a unital $\mathbb Q$-algebra $B$ which is a right and left chain domain and whose ideals are precisely
\[
 0\subsetneq L_1\subsetneq L_2\subsetneq\cdots
 \subsetneq L_\omega\subsetneq B,\qquad
 L_\omega=\bigcup_{n\ge1}L_n,
\]
with $B/L_n\cong B$ for positive integers $n$ and $B/L_\omega\cong\mathbb Q$.
\end{lemma}
\begin{proof}
We use \cite[Example~2, Lemma~1 and Proposition~4]{MR}. Let $G$ be the group of affine transformations $t\mapsto at+b$ with $a,b\in\mathbb Q$ and $a>0$, ordered on the left by their values at a fixed positive irrational number. Its subgroup of translations is normal, and both this subgroup and the quotient by it are torsion-free abelian. Let $\Gamma=G^{\mathbb N}$ with the lexicographic left order and let $\Gamma^+$ consist of its positive elements, including the identity $e$. In the terminology of \cite{MR}, the nonempty proper semigroup ideals of $\Gamma^+$ are the increasing sequence $H_n$ ($n\ge1$), where $H_n$ consists of elements having a nonidentity coordinate among the first $n$ coordinates, and $H_\omega=\bigcup_n H_n=\Gamma^+\setminus\{e\}$. They are completely prime, and the complement of $H_n$ is isomorphic as a semigroup to $\Gamma^+$ by shifting coordinates.

Form the semigroup algebra $\mathbb Q[\Gamma^+]$ and localize at the set of elements with nonzero coefficient at $e$. Proposition~4 of \cite{MR} proves that this localization exists on both sides, is a unital right and left chain domain, and that its proper nonzero ideals correspond to the nonempty proper semigroup ideals just described. If $L_n$ and $L_\omega$ are the resulting ideals, the quotient by each $L_n$ is isomorphic to the original localization by the same proposition and the coordinate shift. The quotient by $L_\omega$ is $\mathbb Q$. The localization in Proposition~4 applies over an arbitrary coefficient field; here we use $\mathbb Q$, not the radical-ring construction over a finite field in \cite{MR}.
\end{proof}

\begin{theorem}\label{thm:goldie}
There exists a fully prime domain $R$ such that:
\begin{enumerate}[label=\textup{(\roman*)}]
\item $R$ is right and left Goldie;
\item $R$ is neither right nor left Noetherian;
\item $R$ is both right and left primitive;
\item $R$ has countably infinitely many ideals and satisfies the descending chain condition on two-sided ideals.
\end{enumerate}
In fact, every nonzero factor ring of $R$ is right and left primitive, and $H(R)\ne0$.
\end{theorem}
\begin{proof}
Take $B$ as in Lemma~\ref{lem:chain} and set $R=W(B)$. By Lemma~\ref{lem:weyl}, the ideals of $R$ are $0$, $L_nR$ for $n\ge1$, $L_\omega R$, and $R$, ordered in the same way as the ideals of $B$. Every proper factor is a domain by Lemmas~\ref{lem:chain} and~\ref{lem:weyl}, so $R$ is fully prime. The infinite ascending chain of ideals rules out both Noetherian conditions, and the list shows that there are countably infinitely many ideals with least nonzero member $L_1R$. There is no infinite strictly descending sequence in this list: such a sequence would eventually contain a term $L_nR$ with $n$ finite, and the interval below that term has only finitely many members. Thus $R$ satisfies the descending chain condition on two-sided ideals.

We verify the Goldie conditions. As $B$ is a right and left chain domain, two nonzero principal right (respectively left) ideals of $B$ have nonzero intersection. Hence $B$ is an Ore domain on both sides. Let $D$ be its division ring of fractions. The ring $W(D)$ is a right and left Noetherian domain by the Ore polynomial Hilbert basis theorem, and thus is an Ore domain on both sides. Given nonzero $a,b\in W(B)$ there exist nonzero $p,q\in W(D)$ such that $ap=bq$. By the right Ore condition on $B$, choose a common nonzero right denominator $d\in B$ for the finitely many coefficients of $p,q$. The variables commute with $D$, so $pd,qd\in W(B)$ and
\[
 a(pd)=b(qd)\ne0.
\]
This proves the right Ore condition for $R$. The left Ore condition follows by clearing left denominators. Therefore $R$ is right and left Goldie: on each side a domain satisfying the Ore condition has uniform dimension one and satisfies the ascending chain condition on annihilators.

It remains to prove primitivity. If $J(R)\ne0$, the ideal correspondence in Lemma~\ref{lem:weyl} yields a nonzero $b\in J(R)\cap B$. Then $bx\in J(R)$, so $1-bx$ must be a unit. But its total degree is one, and total degrees of nonzero elements of $R$ are additive under multiplication since the associated graded ring is a domain. Hence $1-bx$ cannot be a unit. This contradiction shows that $J(R)=0$. Since $H(R)=L_1R\ne0$, Proposition~\ref{prop:semi} gives both right and left primitivity.

For any positive integer $n$, $R/L_nR\cong W(B/L_n)\cong W(B)=R$, and $R/L_\omega R\cong W(\mathbb Q)$ is simple. Together with the zero ideal these are all proper ideals, so every nonzero factor ring is right and left primitive.
\end{proof}

\begin{remark}
The chain domain is the published construction of \cite{MR}; the coefficient-field choice and the explicitly verified passage to $W(B)$ give the asserted combination of properties. We do not claim novelty for the chain-domain construction itself or for the usual coefficient-ideal computation for the Weyl extension. Its ascending chain of ideals and its least nonzero ideal distinguish it from the primitive Noetherian domain in Corollary~\ref{cor:newexample}. Both are Goldie domains, primitive on both sides, and both have primitive nonzero factor rings, but their ideal lattices exhibit opposite chain-condition behavior and different hearts. The Goldie example is therefore not a weaker version of the Noetherian construction.
\end{remark}

\section{Further questions}
The construction settles the least-ideal and finiteness questions negatively. The following problems remain in the class of right and left Noetherian fully prime rings.
\begin{question}
If $R$ is right primitive, is every nonzero factor ring of $R$ right primitive?
\end{question}
The corresponding left question is obtained by passage to the opposite ring. Proposition~\ref{prop:quotientreduction} gives a reduction to countable rings. Corollary~\ref{cor:newexample} is not a counterexample: all its nonzero factors are primitive.

\begin{question}
Does right primitivity imply left primitivity in this class?
\end{question}
The module criterion in Theorem~\ref{thm:primitive} is one-sided, whereas the heart characterizations in Theorems~\ref{thm:main} and~\ref{thm:projective} are symmetric. The new example shows that the latter characterize a strictly stronger property than primitivity; they do not settle this question.

\appendix
\section{Kase's coefficient domain}\label{app:kase}
The construction and the results of this appendix are due to Kase \cite[Sections~2--7]{Kase}. Following Kase's arguments, we present the construction and proofs of its ideal classification, countability, and both Noetherian conditions, including the detailed local calculation in \cite[Proposition~5.1]{Kase} and the separate left and right descent arguments. The assertions concerning the primitive spectra are proved directly in the proof of Example~\ref{ex:kase}. The exposition adapts the cited version of his preprint (CC BY 4.0) and expands the algebraic details. The exact calculation of the module Krull dimensions in \cite[Section~9]{Kase} is not needed here. The author independently checked the written mathematical arguments for the results used here, with the assistance acknowledged below. This verification does not rely on the Lean formal verification reported in Kase's preprint \cite[p.~18]{Kase}; the Lean formalization itself was not independently rerun.

We first record an order-theoretic observation used in both the finite stages and the descent.

\begin{lemma}[{\cite[Section~3]{Kase}}]\label{kase:acc}
If a poset \(L\) satisfies ACC, the poset \(\F(L)\) of nondecreasing sequences in \(L\)
with coordinatewise order satisfies ACC.
\end{lemma}
\begin{proof}
For a nondecreasing sequence \(f_m\) of such sequences, put \(a_{m,j}=f_m(j)\).
The diagonal \(a_{m,m}\) is eventually constant, say \(c\) from index \(N\).
If \(m,j\ge N\), then
\[
 a_{\min(m,j),\min(m,j)}\le a_{m,j}\le a_{\max(m,j),\max(m,j)}.
\]
Thus \(a_{m,j}=c\). For each of the finitely many columns \(j<N\), ACC gives eventual
constancy. The maximum of the corresponding indices and \(N\) gives stabilization
of the whole sequence \(f_m\).
\end{proof}
\subsection{The coefficient field and derivations}\label{kase:part1}
\subsubsection*{One block}
Take the rational function field \(F\) over \(\mathbb Q\) on the independent variables
\[
 t_i,\qquad G^{(i)}_{r,\ell}\quad(i,r,\ell\in\mathbb N_0).
\]
Let \(W_i\) be the field generated over \(\mathbb Q\) by block \(i\), and \(K_i\) the field generated
by all blocks of smaller index, so \(K_0=\mathbb Q\).
For a fixed block suppress \(i\), put \(K=K_i\), \(L=K_{i+1}\), and \(g=G_{0,1}\).
Define derivations, zero on other blocks, by
\[
 \partial t=1,\quad \partial G_{r,\ell}=G_{r,\ell+1},\quad
 \Delta t=G_{0,0},\quad\Delta G_{r,0}=G_{r+1,0},
\]
\[
 \Delta G_{r,\ell+1}=\partial(\Delta G_{r,\ell})-g G_{r,\ell+1}.
\]
The recursion only uses previously assigned values. The product and quotient rules
uniquely extend each assignment to a derivation. On \(t\), the commutator
\([\Delta,\partial](t)=-G_{0,1}=-g\partial t\); on \(G_{r,\ell}\) the recursion gives
\(-gG_{r,\ell+1}\). They kill other blocks, proving the derivation identity
\[
 [\Delta,\partial]=-g\partial. \tag{K2.2}
\]
Put \(L_0=K,\ L_1=K(t)\) and
\(L_{r+2}=K(t,G_{s,\ell}:0\le s\le r,\ \ell\ge0)\).
These fields exhaust \(L\) and are \(\partial\)-stable. We have
\begin{equation}\label{kase:row}
 \Delta G_{r,\ell}=G_{r+1,\ell}+v_{r,\ell},\qquad v_{r,\ell}\in L_{r+2}.
\end{equation}
Indeed \(v_{r,0}=0\), and \(v_{r,\ell+1}=\partial v_{r,\ell}-gG_{r,\ell+1}\)
also lies in \(L_{r+2}\).

For \(k=0\) put \(P=\partial/\partial t\), \(Q=\partial/\partial G_{0,0}\).
For \(k=r+1>0\) put \(P=P_{k,\ell}=\partial/\partial G_{r,\ell}\) and
\(Q=Q_{k,\ell}=\partial/\partial G_{r+1,\ell}\).
These are ordinary partial derivatives, distinct from the block derivations.
\begin{lemma}[{\cite[Lemma~2.1]{Kase}}]
For each \(k\) the common kernel of the specified \(P\)'s on \(L_{k+1}\) is \(L_k\).
Each \(Q\) kills \(L_{k+1}\) and every \(\partial^jg\), \(j\ge0\).
For \(f\in L_{k+1}\), \(Q\Delta f=P f\). Also \(\ker(\partial:L\to L)=K\).
\end{lemma}
\begin{proof}
For a reduced nonzero rational function \(a/b\) in one variable over a characteristic
zero field, zero derivative implies \(a'b=ab'\); coprimality gives \(a\mid a'\) and
\(b\mid b'\), so both are constant in that variable. Every rational function uses only
finitely many variables, proving the common kernel by repeated application.
Since \(\partial^j g=G_{0,j+1}\), \(Q\) kills these variables: when \(k=0\) it
differentiates \(G_{0,0}\) only, and when \(k>0\) it differentiates a higher row.
It kills \(L_{k+1}\) by its definition. Thus \(Q\Delta\) satisfies the derivation rule on
\(L_{k+1}\) (the cross terms vanish). Its values on the generators agree with \(P\)
by \eqref{kase:row} and the value of \(\Delta t\).

If \(\partial f=0\), choose the largest column \(\ell\) occurring in any row \(r\) of \(f\).
In the finite expression
\[
 \partial f=\frac{\partial f}{\partial t}
       +\sum_{s,j}\frac{\partial f}{\partial G_{s,j}}G_{s,j+1}
\]
the absent variable \(G_{r,\ell+1}\) occurs solely as multiplier at \((r,\ell)\).
Differentiating with respect to it gives \(\partial f/\partial G_{r,\ell}=0\).
Remove this variable by the rational-function argument; repeating for the finitely
many variables leaves \(f\in K(t)\). As \(\partial t=1\), this gives \(f\in K\).
\end{proof}
\subsubsection*{Across blocks}
Restore \(g_i=G^{(i)}_{0,1}\), and set
\[
 h_0=0,\quad h_{s+1}=t_s+\sum_{j<s}G^{(s)}_{2j+1,0}t_j\in K_{s+1}.
\]
For each \(i\) define a derivation by the block rules
\[
 \delta_i|_{W_m}=
 \begin{cases}0&m<i,\\ \partial_m&m=i,\\ c_{i,m}\Delta_m&m>i,\end{cases}
 \qquad c_{i,m}=\delta_i(h_m)\quad(m>i).
\]
This uses only earlier blocks to define each \(c_{i,m}\), hence is not circular.
It preserves each \(K_m\) and kills \(K_i\).
\begin{lemma}[{\cite[Lemma~2.2]{Kase}}]\label{kase:cross}
For \(i<j\), \([\delta_i,\delta_j]=-c_{i,j}g_j\delta_j\).
All \(c_{i,n}\) for \(i<n\) are nonzero. If \(m<n\), then
\(c_{0,n},\ldots,c_{m-1,n}\) are algebraically independent over \(K_m\).
\end{lemma}
\begin{proof}
Both sides kill \(K_j\). On block \(j\), use \(\delta_j(c_{i,j})=0\) and (K2.2).
Assuming the identity on \(K_m\), \(m>j\), for \(u\in W_m\) the chain rule gives
\[
\begin{aligned}
 [\delta_i,\delta_j](u)
 &=\big(\delta_i(c_{j,m})-\delta_j(c_{i,m})\big)\Delta_m u\\
 &\quad+(c_{j,m}c_{i,m}-c_{i,m}c_{j,m})\Delta_m^2u\\
 &=[\delta_i,\delta_j](h_m)\Delta_m u\\
 &=-c_{i,j}g_j c_{j,m}\Delta_m u.
\end{aligned}
\]
The induction hypothesis applies because \(h_m\in K_m\). This is the required value.

For independence put \(n=s+1\), and
\(A=K_s(G^{(s)}_{0,0},G^{(s)}_{2,0},\ldots,G^{(s)}_{2s,0})\).
For \(i<s\), direct differentiation gives
\[
 c_{i,s+1}
 =c_{i,s}\left(G^{(s)}_{0,0}+\sum_{j<s}G^{(s)}_{2j+2,0}t_j\right)
       +\sum_{j<s}\delta_i(t_j)G^{(s)}_{2j+1,0}.
\]
Over \(A\) this is an affine change of the \(s\) independent odd-row variables.
The matrix \((\delta_i(t_j))_{i,j<s}\) is upper triangular with diagonal entries one
because \(\delta_i(t_j)=0\) for \(j<i\) and \(\delta_i(t_i)=1\).
It is invertible; hence the new \(s\) variables are independent over \(A\).
As \(K_m\subseteq A\) for \(m\le s\), the first \(m\) give the required independence.
Finally \(c_{s,s+1}=1+\sum_{j<s}G^{(s)}_{2j+1,1}t_j\ne0\) by independence of these
column-one variables over \(K_s\). This includes \(s=0\).
\end{proof}

\subsection{Finite operator rings}\label{kase:part2}
\subsubsection*{Operator realization and normal forms}
In \(\operatorname{End}_{\mathbb Z}(F)^{\mathrm{op}}\) identify the scalar \(f\) with its multiplication map.
Put \(X_i=-\delta_i^{\mathrm{op}}\). Reversal of multiplication and the sign give
\([\ X_i,f\ ]=\delta_i(f)\). In the ordinary endomorphism ring,
\(-[\delta_i,\delta_j]=(c_{i,j}g_j)\delta_j\) for \(i<j\); after reversal this is
\(-X_jc_{i,j}g_j\). Thus
\[
 [X_i,f]=\delta_i(f),\qquad [X_i,X_j]=-X_jc_{i,j}g_j \quad (i<j). \tag{K3.1}
\]
The scalar position is important. Define \(D_{r,n}=\langle K_n,X_r,\ldots,X_{n-1}\rangle\)
for \(0\le r\le n\) and \(D_n=D_{0,n}\).
\begin{lemma}[{\cite[Lemma~3.1]{Kase}}]\label{kase:finite}
Each \(D_n\) is a simple domain, left and right Noetherian, with left \(K_n\)-basis
\(X_{n-1}^{a_{n-1}}\cdots X_0^{a_0}\). The simultaneous centralizer of
\(t_0,\ldots,t_{n-1}\) is \(K_n\).
\end{lemma}
\begin{proof}
For \(r<n\), put \(B=D_{r+1,n}\). The relations give \([X_r,B]\subseteq B\)
and \(B\) commutes with \(t_r\). Moving coefficients gives both left and right
coefficient expressions in powers of \(X_r\). If the highest nonzero left coefficient
is \(b_d\), applying \([\,\cdot\,,t_r]\) exactly \(d\) times gives \(d!b_d\ne0\).
This proves uniqueness, and the same computation for right coefficients proves that
normal form too. Centralizing \(t_r\) forces degree zero. Iterating from \(r=0\)
to \(n-1\) gives the basis and the simultaneous centralizer.
The leading coefficient of a product is the ordered product of leading coefficients,
since moving an \(X_r\) across a coefficient has lower degree as its correction.
Induction from the field \(K_n\) proves the domain assertion.

For a right ideal \(I\subseteq D_{r,n}\), let \(L_j(I)\) be the degree-\(j\) left
coefficients of elements of \(I\) of degree at most \(j\).
Right multiplication by \(B\) makes \(L_j(I)\) a right ideal of \(B\);
right multiplication by \(X_r\) gives \(L_j(I)\subseteq L_{j+1}(I)\).
If \(I\subseteq I'\) and all \(L_j\)'s agree, for each element of \(I'\) one can
subtract an element of \(I\) matching its highest coefficient. Induction on degree
gives \(I=I'\). Thus strict increases of ideals give strict increases of sequences.
If \(B\) is right Noetherian, Lemma~\ref{kase:acc} proves the same for \(D_{r,n}\).
Right coefficients with left multiplication by \(B,X_r\) give the left proof.
Descend from \(D_{n,n}=K_n\).

For a nonzero element in a two-sided ideal, successive commutators with
\(t_0,t_1,\ldots,t_{n-1}\), each repeated as many times as the current degree
in the corresponding operator, give a nonzero member of \(K_n\). It is a unit.
\end{proof}
Inclusions \(D_n\subseteq D_{n+1}\) follow from the generators. 

\subsubsection*{Detection and transport}
For a scalar \(h\) write \(H_h(u)=[u,h]\). This derivation lowers total operator
degree on stages containing \(h\): it replaces operators by scalars, and moving
scalars or reordering operators cannot raise degree. Thus it is locally nilpotent.
Write \((\star_s)\) for the condition that some \(H_{h_s}^d(q)\) lies in \(K_s^\times\).
Then \(H_{h_s}^{d+1}(q)=0\). Opposite rings change each \(d\)-fold commutator by
\((-1)^d\), so the condition is unchanged.
\begin{lemma}[{\cite[Lemma~3.2]{Kase}}]\label{kase:detect}
Every \(0\ne p\in D_m\) satisfies \((\star_s)\) for \(s>m\);
\(X_j\) satisfies \((\star_s)\) for \(s>j\).
\end{lemma}
\begin{proof}
Let \(d\) be the leading total degree and \(f\) the nonzero commutative homogeneous
top symbol over \(K_m\). After \(d\) applications of \(H_{h_s}\), only degree-\(d\)
terms survive, with exactly one differentiation at each operator. All resulting
factors \(c_{i,s}\) commute, and the iterated Leibniz rule yields
\[
 H_{h_s}^d(p)=d!f(c_{0,s},\ldots,c_{m-1,s})\in K_s^\times
\]
by Lemma~\ref{kase:cross}. For \(X_j\) use \([X_j,h_s]=c_{j,s}\ne0\).
\end{proof}
Fix \(i\), abbreviate \(E=D_{i+1}\), \(X=X_i\), \(K=K_i\), \(L=K_{i+1}\),
\(g=g_i\). We have \(KX=XK\) and \(X_a X=X(X_a-c_{a,i}g)\) for \(a<i\).
By multiplying generator words, \(D_iX\subseteq XE\). Cancellation of \(X\ne0\)
in the domain \(E\) defines a unital injective homomorphism
\[
 dX=X\phi_i(d),\qquad \phi_i|_K=\operatorname{id},\qquad
 \phi_i(X_a)=X_a-c_{a,i}g. \tag{K3.2}
\]
Indeed \(dd'X=dX\phi_i(d')=X\phi_i(d)\phi_i(d')\);
addition and injectivity also follow by cancellation.
\begin{lemma}[{\cite[Lemma~3.3]{Kase}}]\label{kase:preserve}
If \(q\in D_i\) satisfies \((\star_s)\) for \(s\ge i\), so does \(\phi_i(q)\).
\end{lemma}
\begin{proof}
For \(s=i\), \(\phi_i\) fixes \(K_i\), including \(h_i\), so it preserves the iterates.
For \(s>i\) put \(H=H_{h_s}\); \(H(X)=c_{i,s}\ne0\), \(H^2(X)=0\).
Write \(H^d(q)=a\in K_s^\times\), and let \(e\) be the last nonzero order for
\(\phi_i(q)\) (local nilpotence). The last nonzero derivatives of \(qX=X\phi_i(q)\)
are respectively
\[
 (d+1)ac_{i,s},\qquad (e+1)c_{i,s}H^e(\phi_i(q)),
\]
at orders \(d+1,e+1\). The product rule and the domain property ensure these
values are nonzero. Therefore \(e=d\), and cancellation using the commutativity
of \(K_s\) gives \(H^e(\phi_i(q))=a\).
\end{proof}

\subsubsection*{Relative basis}
\begin{lemma}[{\cite[Lemma~3.4]{Kase}}]\label{kase:relative}
Let \(B=D_i\) or \(\phi_i(D_i)\) inside \(E=D_{i+1}\), and \(T=X_i\).
Also allow both opposite rings, with \(T=-X_i^{\mathrm{op}}\).
For a vector space basis \(\mathcal U\) of \(L\) over \(K\), the left \(B\)-module
decomposition is
\[
 E=\bigoplus_{e\ge0,\ f\in\mathcal U} B T^ef . \tag{K3.3}
\]
In both conventions, \([T,f]=\partial_i(f)\) for \(f\in L\).
\end{lemma}
\begin{proof}
Older generators \(Z\) of \(B\) may be translated by scalars.
In all choices, \([Z,L]\subseteq L\), \([Z,T]\in\langle L,T\rangle\), and \(K\)
commutes with \(T\). The finite sums \(bT^ef\) with \(f\in L\) span an additive
group containing 1. It is stable under right multiplication by \(L\), by \(T\)
using \(fT=Tf-\partial_i f\), and by \(Z\): first move \(Z\) past \(f\) using
\(fZ=Zf-[Z,f]\), then past the powers of \(T\). The extra terms from these
commutators lie in the ring generated by \(L,T\), and can be expressed in
\(T^ef\) form. These generators generate \(E\); expanding \(f\) over \(K\) and
commuting the \(K\)-coefficients past \(T\) gives the asserted span.

For directness, choose a nontrivial finite relation with smallest maximum
total operator degree of its coefficients in the copy of \(D_i\) or its opposite.
All \(t_j\) for \(j<i\) commute with \(T^ef\). Taking the commutator of the relation
with \(t_j\) lowers its maximum coefficient degree unless all new coefficients
vanish. Hence every coefficient commutes with every such \(t_j\).
The finite-stage centralizer calculation, also valid in the opposite ring and
in the copy under \(\phi_i\) fixing \(K\), puts the coefficients in \(K\).
Let \(e\) be the largest exponent of \(T\) occurring with a nonzero coefficient.
Applying \(e\) commutators with \(t_i\), for which \([T,t_i]=1\), gives
\(e!\sum_f b_{e,f}f=0\), contradicting independence over \(K\).
\end{proof}
Choose \(1\in\mathcal U\). Expanding an arbitrary \(u=\sum \phi_i(d)X^ef\)
and multiplying by \(X\) gives \(Xu=\sum dX^{e+1}f\).
The relative basis for \(B=D_i\) then gives
\[
 D_i\cap X_iD_{i+1}=0. \tag{K3.4}
\]
\subsection{The infinite ring and its ideals}\label{kase:part3}
Write \(w_{i,j}=X_i\cdots X_{j-1}\) for \(i\le j\), \(w_{i,i}=1\), \(w_j=w_{0,j}\).
In the domain \(\bigcup_nD_n\) put
\[
 S_i=\sum_{j\ge i}w_{i,j}D_j,\qquad R=S_0. \tag{K4.1}
\]
Only finite sums occur. In this appendix $R=S_0$ denotes $R_K$ of Example~\ref{ex:kase}. In a relation with largest index \(j>i\), the last summand
lies in \(X_{j-1}D_j\) by (K3.2), and previous summands in \(D_{j-1}\).
(K3.4) and cancellation of \(w_{i,j}\ne0\) give zero last coefficient; induction
proves directness. Thus \(S_i=D_i\oplus X_i S_{i+1}\).
For ring closure truncate at a finite last stage \(N\), and work backwards
from the ring \(D_N\). Suppose the next truncated sum \(U\) is a ring containing
\(D_{i+1}\); then \(D_i+X_i U\subseteq U\), and \(X_i U\) is a two-sided ideal
in that sum, because
\[
 dX_i u=X_i\phi_i(d)u,\qquad (X_i u)d=X_i(ud),\qquad
 (X_i u)(X_i v)=X_i(uX_i v).
\]
Thus the sum is a subring. Backward induction and the finite-support union give
\(S_i\subseteq S_{i+1}\) and ring closure. Every \(S_i\) is a domain.

Projection \(S_i\to D_i\) along \(X_iS_{i+1}\) is a unital homomorphism, whose restriction
to \(R\) is
\[
 \pi_i(\sum_j w_jd_j)=\sum_{j\le i}w_jd_j,\qquad
 P_i=\ker\pi_i=w_{i+1}S_{i+1}. \tag{K4.2}
\]
Its image is contained in \(R\cap D_i\), so it is an endomorphism of \(R\) and
\(P_i\) is completely prime. We have \(R/P_0\cong\mathbb Q\),
\(w_{i+1}\in P_i\setminus P_{i+1}\), and \(\bigcap P_i=0\) by finite support.
Every finite set lies in some \(D_m\), whereas \(w_{m+1}\notin D_m\) by (K3.2)--(K3.4);
thus \(R\) is not finitely generated as a \(\mathbb Q\)-algebra. Countability follows from the
countable variables and finite rational expressions and operator words.

\begin{proposition}[{\cite[Proposition~4.1]{Kase}}]
All nonzero proper ideals are precisely the \(P_i\), and \(IJ=I\cap J\) for all ideals.
\end{proposition}
\begin{proof}
For nonzero \(J\), take \(0\ne u\in J\cap D_m\). Since \(uw_m\ne0\) and \(D_m\)
is simple, choose finitely many \(a_\nu,b_\nu\in D_m\) with
\(\sum_\nu a_\nu uw_m b_\nu=1\). Then for \(t\in S_m\),
\[
 w_mt=\sum_\nu(w_ma_\nu)u(w_mb_\nu t)\in J,
\]
since both factors adjoining \(u\) lie in \(w_mS_m\subseteq R\).
For \(m=0\) this implies \(J=R\); otherwise \(P_{m-1}\subseteq J\).
If \(J\) is proper choose the least \(n\) with \(P_n\subseteq J\).
For \(y\in J\setminus P_n\), the nonzero \(\pi_n(y)\) lies in \(J\cap D_n\)
since \(y-\pi_n(y)\in P_n\). The preceding argument with \(m=n\) contradicts
properness if \(n=0\) and minimality if \(n>0\). Thus \(J=P_n\).

Always \(IJ\subseteq I\cap J\). If \(IJ\ne R\) it is completely prime, including
\(IJ=0\) by the domain property. For \(u\in I\cap J\), \(u^2\in IJ\)
implies \(u\in IJ\); the case \(IJ=R\) is immediate.
\end{proof}
\subsection{Right ideals in a single extension}\label{kase:part4}
The main local calculation is the following proposition of Kase. We reproduce its proof in detail, for both the ordinary and opposite rings.

\subsubsection*{The two operator conventions}
Fix \(i>0\). Abbreviate \(K=K_i,\ L=K_{i+1},\ h=h_i,\ g=g_i\),
\(\partial=\partial_i,\ \Delta=\Delta_i\). For \(a<j\) define older transported
operators recursively by
\[
 U_{a,a+1}=X_a,\qquad U_{a,j+1}=\phi_j(U_{a,j}).
\]
Inductively \(U_{a,j}=X_a+\eta_{a,j}\), \(\eta_{a,j}\in K_j\), so (K3.2) gives
\(U_{a,j+1}=U_{a,j}-c_{a,j}g_j\).
Choose one column of the following table; the notation \(c_a\) is specific to that column.
\[
\begin{array}{c|cc}
 &\text{ordinary}&\text{opposite}\\ \hline
 E&D_{i+1}&D_{i+1}^{\mathrm{op}}\\
 B&\phi_i(D_i)&D_i^{\mathrm{op}}\\
 T&X_i&-X_i^{\mathrm{op}}\\
 c_a&c_{a,i}&-c_{a,i}\\
 Z_a&\phi_i(X_a)&U_{a,i}^{\mathrm{op}}\\
 Y_a&X_a&U_{a,i+1}^{\mathrm{op}}
\end{array}
\]
The ring \(B\) is generated by \(K\) and the \(Z_a\)'s: in the opposite
column the translations lie in \(K\). In either column, writing \(Z=Z_a\),
\(c=c_a\), \(Y=Y_a\), the relations are
\begin{equation}\label{kase:localrelations}
\begin{gathered}
 [Z,h]=c\in K^\times,\qquad [Z,K]\subseteq K,\quad [Z,f]=c\Delta f\ \ (f\in W_i),\\
 [T,f]=\partial f\ \ (f\in L),\qquad [Z,T]=-cgT,\qquad Y=Z+cg .
\end{gathered}
\end{equation}
For the ordinary column, \(Z=X_a-c_{a,i}g\). Substituting this into (K3.1)
gives \([Z,T]=-T c_{a,i}g+c_{a,i}\partial g=-c_{a,i}gT\); here \(T\)
commutes with \(c_{a,i}\in K\). The other commutators with scalars are unaffected
by translation. For the opposite column, write \(c'=c_{a,i}\). In the ordinary ring
\([U_{a,i},X_i]=-X_i c'g\), since \(U_{a,i}-X_a\in K\).
Reversing multiplication and using \(T=-X_i^{\mathrm{op}}\) yields
\([Z,T]=[U_{a,i},X_i]^{\mathrm{op}}= -cgT\) where \(c=-c'\).
The old generator commutators with scalars change sign;
\(U_{a,i+1}^{\mathrm{op}}=Z-c'g=Z+cg\). This proves \eqref{kase:localrelations} in both cases.

\begin{proposition}[{\cite[Proposition~5.1]{Kase}}]\label{kase:local}
Suppose \(q\in B\) satisfies \((\star_i)\), and \(V\) is a right ideal of \(E\)
containing \(q\). Then:
\begin{enumerate}[label=(\arabic*)]
\item \(V=(V\cap B)E\).
\item If \(b\in B\), \(y\in E\), and \(b+yT\in V\), then \(y\in V\).
\item For every \(a<i\), if \(yY_a\in V\), then \(y\in V\).
\end{enumerate}
\end{proposition}
\begin{proof}
The condition \(i>0\) allows the choice of one older generator \(Z_a\) even for
the first two assertions. If \(q\) is a nonzero scalar, \(V=E\); the argument
below also covers this case.

\smallskip\noindent\textit{Bounding the row fields.}
For each \(k\ge0\), let \(E_k\) be the additive group consisting of finite sums
\(bT^ef\) with \(b\in B,\ e\in\mathbb N_0,\ f\in L_k\). Put
\[
 V_k=(V\cap E_k)L
\]
(the finite right \(L\)-span). Then \(V_k\subseteq V_{k+1}\subseteq V\),
and \(\bigcup_k V_k=V\) by Lemma~\ref{kase:relative} and the finite row support
of each coefficient. Also \(E_0=\sum_{e\ge0}BT^e\) because \(T\) commutes with \(K\).
We identify a subring over which these spans are submodules.

Let \(C=\{u\in E:[u,h]=0\}\), a subring, and fix \(a<i\).
Write \(u=c_a^{-1}Z_a\in B\) and \(H=H_h\). Then \(H(u)=1\), \([H(u),v]=0\)
for every \(v\), and \(H\) is locally nilpotent on \(E\) by Lemma~\ref{kase:detect} and the total-degree calculation preceding it.
For each \(v\in E\), take \(d\) with \(H^{d+1}(v)=0\).
As \(H^d(v)\in C\), the element \(v-u^d H^d(v)/d!\) is killed by \(H^d\).
Induction on \(d\) writes \(v\) as a sum of \(u^j C\) terms;
subtracting \(H^d(v)u^d/d!\) proves the left-coefficient expression.
If such a sum is zero, applying the highest occurring power of \(H\) gives
a nonzero factorial times its highest nonzero coefficient, a contradiction.
Thus
\begin{equation}\label{kase:centralform}
 E=\bigoplus_{d\ge0}u^d C=\bigoplus_{d\ge0} C u^d,\qquad [u,C]\subseteq C.
\end{equation}
The inclusion follows from
\(H([u,v])=[H(u),v]+[u,H(v)]=[1,v]=0\) for \(v\in C\).

For a right ideal \(I\subseteq C\), the left-coefficient expansion gives
\(IE=\sum_{d\ge0} I u^d\) and \(IE\cap C=I\).
Consequently an infinite strictly increasing chain of right ideals of \(C\)
would give one in \(E\). As \(E\) is right Noetherian by Lemma~\ref{kase:finite},
\(C\) is right Noetherian. 

Write \(q=\sum_{j=0}^{d}u^j a_j\), \(a_j\in C\), with \(a_d\ne0\).
The last nonzero iterate of \(H\) is \(H^d(q)=d!a_d\). By \((\star_i)\),
\(a_d\in K^\times\subseteq C^\times\). For \(m\ge d\) and \(b\in C\), moving
\(a_d\) across \(u^{m-d}\), using \([u,C]\subseteq C\), shows that
\[
 q u^{m-d}a_d^{-1}b=u^m b+\text{a sum of terms of degree less than }m .
\]
The coefficient of degree \(m\) is exactly \(a_da_d^{-1}b=b\).
All other terms have lower degree. Subtract these multiples of \(q\) successively.
Thus \(E/qE\) is generated on the right over \(C\) by the images of
\(1,u,\ldots,u^{d-1}\); when \(d=0\) it is zero. Consequently \(E/qE\) is a Noetherian right \(C\)-module.

We must establish that each \(V_k/qE\) is indeed a \(C\)-submodule. Define \(C'\)
as the subring generated by \(L,T\) and all \(A\in B\) satisfying
\begin{equation}\label{kase:Aconds}
 [A,h]=[A,T]=0,\quad [A,K]\subseteq K,\quad [A,W_i]=0.
\end{equation}
Here \(A\) is a variable for an operator. Since \(h\in K\), \(L\) and \(T\)
also commute with \(h\), so \(C'\subseteq C\).
Each \(Z_b-c_bu\), \(b<i\), satisfies \eqref{kase:Aconds}: for example
\([Z_b-c_bu,h]=c_b-c_b=0\), and
\([Z_b-c_bu,T]=-c_bgT+c_bgT=0\), since \(T\) commutes with \(c_b\);
its commutator with \(W_i\) is \(c_b\Delta-c_b\Delta=0\), and its
commutator with \(K\) remains in \(K\). These calculations use
\[
 [u,h]=1,\quad [u,T]=-gT,\quad [u,f]=\Delta f\ (f\in W_i),
 \quad [u,K]\subseteq K,\quad [u,L]\subseteq L .
\]
If \(A\) satisfies \eqref{kase:Aconds}, then \([u,A]\in B\) and also satisfies them.
For instance, the Jacobi identity gives
\[
 [[u,A],h]=[u,[A,h]]-[A,[u,h]]=0,\qquad
 [[u,A],T]=-[A,-gT]=0.
\]
For \(r\in K\) both \([u,[A,r]]\) and \([A,[u,r]]\) lie in \(K\);
for \(r\in W_i\) both vanish since \([u,r]\in W_i\) and \([A,W_i]=0\).
Thus \([u,C']\subseteq C'\), first on the generators (\([u,T]=-gT\)
and \([u,L]\subseteq L\)) and hence on their ring.

The ring generated by \(C'\) and \(u\) includes \(L,T\), and
\(Z_b=(Z_b-c_bu)+c_bu\), so is \(E\). The relation \([u,C']\subseteq C'\)
writes every element of \(E\) as a finite sum \(\sum u^j a_j\), \(a_j\in C'\).
For an element of \(C\) all positive-degree coefficients vanish by
\eqref{kase:centralform}; hence it lies in \(C'\). This proves \(C=C'\).

Each \(E_k\) is closed under right multiplication by \(T\), since
\(fT=Tf-\partial f\) and \(\partial L_k\subseteq L_k\).
If \(A\) satisfies \eqref{kase:Aconds}, then \([A,L_k]\subseteq L_k\):
\(L_k\) is generated by \(K\) and selected variables from \(W_i\), and the
commutator with \(A\) is a derivation into the field on these generators.
Since \([A,T]=0\),
\[
 (bT^ef)A=bA T^ef-bT^e[A,f]\in E_k.
\]
It follows that right multiplication by \(T\) and the indicated \(A\)'s preserves
\(V\cap E_k\). Their action on its right \(L\)-span stays in that span: for
\(v\in V\cap E_k,\ f\in L\),
\[
 (vf)T=(vT)f-v\partial f,\qquad (vf)A=(vA)f-v[A,f].
\]
Right multiplication by \(L\) certainly preserves this span. Since these operators
generate \(C=C'\), \(V_k\) is a right \(C\)-submodule.

Finally \(qbT^e\in V\cap E_0\) for \(b\in B\); Lemma~\ref{kase:relative} shows that
\(qE\subseteq V_0\). Hence
\(V_0/qE\subseteq V_1/qE\subseteq\cdots\) is an ascending chain of right
\(C\)-submodules of the Noetherian module \(E/qE\). It stabilizes.
Their union is \(V/qE\), so for some finite \(k\), \(V=V_k\).

\smallskip\noindent\textit{Removing rows by partial differentiation.}
For a \(K\)-linear map \(D:L\to L\), define
\[
 D^\#(\sum_j b_jT^{e_j} f_j)=\sum_j b_jT^{e_j}D(f_j).
\]
This is well defined: use the unique relative basis in Lemma~\ref{kase:relative};
expanding \(f_j\) in the \(K\)-basis and commuting \(K\) through \(T\) gives the
same result by \(K\)-linearity. If \(D\) is a derivation killing \(L_k\), and
\(V=V_k\), then \(D^\#(V)\subseteq V\). Indeed any element of \(V_k\) is a sum
of \(v f\) with \(v\in V\cap E_k\), \(f\in L\), and
\(D^\#(vf)=vD(f)\).

Suppose \(V=V_{k+1}\). Fix a pair \(P,Q\) for row \(k\) as in Subsection~\ref{kase:part1}.
For \(f\in L_{k+1}\), the derivation \(Q[Z,f]\) equals \(cP f\).
To justify this on all rational expressions, note that \(Q\) kills \(L_{k+1}\),
so the composition \(Q[Z,\,\cdot\,]\) obeys the derivation rule on that subfield;
it kills \(K\) because \([Z,K]\subseteq K\).
Its values on the block generators are \(c Q\Delta f=cP f\).
Now for \(v=\sum bT^ef\in E_{k+1}\) we claim
\begin{equation}\label{kase:PQ}
 Q^\#(vZ)=Q^\#(vY)=-(P^\#v)c .
\end{equation}
For each summand,
\[
 bT^e fZ=bT^e Zf-bT^e[Z,f].
\]
Move \(Z\) left in the first term using
\([T,Z]=cgT\). The expansion is
\[
 bT^e Z f=bZ T^e f+
       \sum_{r=0}^{e-1}bT^r c g T^{e-r} f.
\]
Repeatedly applying \(gT=Tg-\partial g\) writes the correction terms with
right scalar coefficients that are sums of products of \(c,\partial^jg,f\).
The operator \(Q\) kills each of these scalar factors and kills \(f\) itself;
\(bZ\in B\). Thus the first term contributes zero to \(Q^\#\).
The second contributes \(-bT^e cP f\). Since \(c\) commutes with \(T\) and with \(L\),
this is \(-bT^e(P f)c\).
The extra term \(bT^e f(Y-Z)=bT^e fcg\) is killed by \(Q^\#\) too.
Summing proves \eqref{kase:PQ}.

If \(v\in V\cap E_{k+1}\), then \(vZ\in V\). If \(vY\in V\) is known instead,
the same equation applies. Since \(V=V_{k+1}\) and \(Q\) kills \(L_{k+1}\),
\(Q^\#V\subseteq V\). Right multiplying by \(c^{-1}\) gives both implications
\begin{equation}\label{kase:Pacts}
 \begin{aligned}
 v\in V\cap E_{k+1}&\Longrightarrow P^\#v\in V,\\
 v\in E_{k+1},\ vY\in V&\Longrightarrow P^\#v\in V .
 \end{aligned}
\end{equation}

We first prove \(V=V_k\). For a finite expression
\(v=\sum_{j=1}^s b_jT^{e_j}f_j\in V\cap E_{k+1}\) induct on its number
of nonzero terms \(s\). Omit zero terms, and normalize one nonzero coefficient
on the right to 1 by multiplying all \(f_j\) by its inverse within \(L_{k+1}\).
This preserves membership in \(V\) and \(E_{k+1}\); multiplication can be
undone in the right \(L\)-space \(V_k\). If all coefficients now lie in \(L_k\),
then \(v\in V\cap E_k\). Otherwise the common kernel assertion of Subsection~\ref{kase:part1} supplies
a \(P\) and coefficient \(f_j\) with \(P f_j\ne0\).
Both elements
\[
 P^\#v,\qquad v-(P^\#v)(P f_j)^{-1} f_j
\]
belong to \(V\cap E_{k+1}\), by \eqref{kase:Pacts} and right ideal closure.
The first loses the normalized term, because \(P(1)=0\); the second loses term \(j\).
They have fewer terms and satisfy the same field bound since \(P\) preserves
\(L_{k+1}\). Induction puts both in \(V_k\), and thus \(v\in V_k\).
Every \(v\in V\cap E_{k+1}\) has been covered, so taking \(L\)-spans gives \(V=V_k\).
Starting from the finite bound proved in Step I, repeat down to \(k=0\):
\begin{equation}\label{kase:rowszero}
 V=(V\cap E_0)L,\qquad V=V_k\quad\text{for every }k\ge0 .
\end{equation}

We also need the second implication of \eqref{kase:Pacts}. Fix \(a<i\) and suppose
\(yY_a\in V\). Choose \(k+1\) large enough to contain all coefficients of \(y\)
in some finite relative expression. If some coefficient \(f_j\notin L_k\),
choose \(P\) with \(P f_j\ne0\). By \eqref{kase:Pacts} applied to \(y\),
\[
 y'=y-(P^\#y)(P f_j)^{-1}f_j
\]
is congruent to \(y\) modulo \(V\), still satisfies \(y'Y_a\in V\),
and has fewer terms in \(E_{k+1}\).
Continue until all remaining coefficients lie in \(L_k\); then reduce the row
index. There are finitely many rows and the number of terms decreases at every
within-row step. Eventually we obtain
\begin{equation}\label{kase:Yreduce}
 y\equiv v\pmod V,\qquad v\in E_0,\qquad vY_a\in V.
\end{equation}
Unlike the first reduction, this one does not normalize by a scalar, which need not preserve \(yY_a\in V\).

\smallskip\noindent\textit{Separating powers of the new operator.}
For \(e\ge0\) let \(J_e\) be the ordinary partial derivative with respect to
\(G_{0,e+1}=\partial^e g\).
Every \(J_e\) kills \(K=L_0\), hence \(J_e^\#V\subseteq V\) by \eqref{kase:rowszero}.
Let \(v=\sum_{j=0}^e b_jT^j\in E_0\), with \(b_e\ne0\) when \(v\ne0\).
For \(e>0\) we prove
\begin{equation}\label{kase:detectcoeff}
 J_e^\#(vZ)=J_e^\#(vY)=(-1)^e b_e c .
\end{equation}
Here \(Z=Z_a,Y=Y_a,c=c_a\), for any fixed \(a<i\).
By expanding a commutator and applying the scalar-moving rule repeatedly,
\[
 T^j Z=ZT^j+\sum_{r=0}^{j-1}T^r c g T^{j-r},
 \qquad
 gT^s=\sum_{\ell=0}^s (-1)^\ell\binom{s}{\ell}T^{s-\ell}\partial^\ell g.
\]
The second formula follows by induction on \(s\): multiplying by \(T\) on the right
and moving each \(\partial^\ell g\) through it gives the binomial recursion.
In the first formula the coefficient \(c\in K\) commutes with \(T\), so after
using the second,
\[
 T^j Z=ZT^j+
 \sum_{r=0}^{j-1}\sum_{\ell=0}^{j-r}
   (-1)^\ell\binom{j-r}{\ell}c\,T^{j-\ell}\partial^\ell g.
\]
When \(j\le e\), the sole term having the variable \(G_{0,e+1}\) as its final
scalar coefficient is the one with \(j=e,\ r=0,\ \ell=e\);
all terms \(ZT^j\) have coefficient 1 on the right.
Its coefficient is \((-1)^e c\). All other displayed scalar coefficients
are differentiated to zero by \(J_e\). The term \(T^j(Y-Z)=T^jcg\)
has final scalar \(g\), killed by \(J_e\) when \(e>0\).
Multiplying by \(b_j\) on the left and summing proves \eqref{kase:detectcoeff}.
When \(e=0\), the needed additional formula is
\begin{equation}\label{kase:degreezero}
 J_0^\#(b_0Y)=b_0c,
\end{equation}
since \(b_0Y=b_0Z+b_0cg\).

For \(v\in V\cap E_0\) of positive degree, \(vZ\in V\) and
\eqref{kase:detectcoeff} puts \(b_e c\in V\); multiplying by \(c^{-1}\) gives
\(b_e\in V\cap B\). Subtract \(b_eT^e\), iterate, and at degree zero the
remaining coefficient is already in \(V\cap B\).
Combined with \eqref{kase:rowszero} and the relative spanning property this gives
\[
 V=\sum_{e\ge0}(V\cap B)T^e L=(V\cap B)E .
\]
The reverse inclusion is automatic for the right ideal \(V\).
This proves (1) of Proposition~\ref{kase:local}.

To prove (3), take \(v\) as in \eqref{kase:Yreduce}. From \(vY\in V\) use
\eqref{kase:detectcoeff} for positive degree and \eqref{kase:degreezero} at degree zero.
At each positive degree, \(b_e\in V\) as before, so subtracting \(b_eT^e\)
preserves \(vY\in V\). Consequently every coefficient of \(v\) lies in \(V\),
and \(v\in V\). The congruence \(y\equiv v\pmod V\) proves \(y\in V\).

\smallskip\noindent\textit{Separating the constant term.}
Choose a \(K\)-basis \(\mathcal U\) containing 1. By (1) and the left \(B\)-basis
of Lemma~\ref{kase:relative}, if \(I=V\cap B\), an element
\(\sum b_{e,f}T^ef\) lies in \(V=IE\) if and only if every \(b_{e,f}\in I\).
In fact taking a product \(i e'\) with \(i\in I\) and expanding \(e'\) in
that basis gives coefficients in \(I\), since \(I\) is a right ideal of \(B\).
Conversely each term with coefficient in \(I\) lies in \(V\).
If \(b+yT\in V\), \(b\in B\), write \(y\) in this basis and let \(e\) be its
largest exponent (when \(y\ne0\)). From
\[
 (b_{e,f}T^ef)T=b_{e,f}T^{e+1}f-b_{e,f}T^e\partial f,
\]
only the first term contributes to the degree-\(e+1\) part after reexpanding
the scalars in the \(K\)-basis; \(b\) has degree zero. Therefore each highest
coefficient of \(y\) lies in \(I\). Subtract the whole highest part of \(y\),
which lies in \(V\) and whose product by \(T\) is in \(V\).
The new \(y\) still satisfies the hypothesis and has lower degree.
Finite induction proves \(y\in V\), establishing (2). The zero case is immediate.

\end{proof}

\subsection{Transport and ACC at a late stage}\label{kase:part5}
\subsubsection*{Transport identities}
The two following columns let us prove the Noetherian assertions separately with one
right-module argument. In the opposite column all products in the displayed formulas
are taken in the opposite rings.
For \(d\in B_j\), \(z\in A_{j+1}\), and \(a<j\), set
\[
\begin{array}{c|cc}
 &\text{ordinary}&\text{opposite}\\ \hline
 A_j&S_j&S_j^{\mathrm{op}}\\
 B_j&D_j&D_j^{\mathrm{op}}\\
 x_j&X_j&X_j^{\mathrm{op}}\\
 \lambda_j(z)&x_jz&zx_j\\
 \mu_j(d+\lambda_j(z))&\phi_j(d)+zx_j&d+zx_j\\
 \chi_{a,j}&X_a&U_{a,j}^{\mathrm{op}}
\end{array}
\]
In the ordinary column \(A_j=B_j\oplus x_jA_{j+1}\) additively.
For \(y=d+x_jz\), the equality \(yx_j=x_j(\phi_j(d)+zx_j)\) proves
\(\mu_j\) multiplicative, additive and injective by cancellation. In the
opposite column \(A_j=B_j\oplus A_{j+1}x_j\) and \(\mu_j\) is simply
the inclusion. Both maps are unital. The identities needed below are
\begin{equation}\label{kase:transport}
 \begin{gathered}
 y\lambda_j(t)=\lambda_j(\mu_j(y)t),\qquad
 \mu_j(\lambda_j(z))=zx_j,\\
 \chi_{a,a+1}=x_a,\qquad
 \lambda_j(z)\chi_{a,j}=\lambda_j(z\chi_{a,j+1}) \quad(a<j).
 \end{gathered}
\end{equation}
For the ordinary column, the first is \(yx_jt=x_j\mu_j(y)t\); the second
and others follow from the definitions and \(\chi_{a,j}=X_a\).
For the opposite column, the first is \(y(tx_j)=(yt)x_j\), and the second
and third clear. For the last, the ordinary-ring relation
\(U_{a,j} X_j=X_j\phi_j(U_{a,j})=X_j U_{a,j+1}\) becomes
\(x_j\chi_{a,j}=\chi_{a,j+1}x_j\) in the opposite ring.

Fix \(n>0\) and \(p\in B_n\) satisfying \((\star_s)\) for all \(s\ge n\).
Let \(q_n=p\), \(q_{j+1}=\mu_j(q_j)\in B_{j+1}\).
By Lemma~\ref{kase:preserve} in the ordinary column and inclusion in the opposite
column, \(q_j\) satisfies \((\star_s)\) for \(s\ge j\) and \(q_{j+1}\)
satisfies \((\star_j)\). For a right ideal \(V_n\subseteq A_n\) containing
\(p\), define recursively
\begin{equation}\label{kase:Vdef}
 V_{j+1}=\{z\in A_{j+1}:\lambda_j(zt)\in V_j\ \text{for every }t\in A_{j+1}\}
 \quad(j\ge n).
\end{equation}
Additivity of \(\lambda_j\) gives an additive group; multiplication of \(z\)
by \(u\in A_{j+1}\) is allowed because \((zu)t=z(ut)\).
Therefore \(V_{j+1}\) is a right ideal. For \(y\in V_j,\ t\in A_{j+1}\) we have
\(\lambda_j(\mu_j(y)t)=y\lambda_j(t)\in V_j\). Taking \(t=1\) in the
definition of \(V_{j+1}\) and iterating gives
\begin{equation}\label{kase:Vinc}
 \mu_j(V_j)\subseteq V_{j+1},\qquad \lambda_j(V_{j+1})\subseteq V_j,
 \qquad q_j\in V_j .
\end{equation}
At step \(j\), Proposition~\ref{kase:local} applies with \(E=B_{j+1}\),
\(B=\mu_j(B_j)\), \(q=q_{j+1}\), and \(V=V_{j+1}\cap B_{j+1}\).
It is a right ideal of the finite stage containing the specified \(q\);
the local hypotheses have been verified. In the ordinary column \(Y_a=\chi_{a,j+1}\)
and \(T=x_j\); in the opposite column \(Y_a=\chi_{a,j+1}\) and \(T=-x_j\).
The assertion (2) of Proposition~\ref{kase:local} uses \(x_j\) in either case
after replacing \(y\) by \(-y\) when needed.

\subsubsection*{Finite-depth induction}
\begin{lemma}[{\cite[Lemma~6.1]{Kase}}]\label{kase:depth}
For every \(j\ge n\), \(d\in B_j\), \(z\in A_{j+1}\),
\begin{equation}\label{kase:split}
 d+\lambda_j(z)\in V_j\quad\Longleftrightarrow\quad d\in V_j,\ z\in V_{j+1}.
\end{equation}
For \(b\in\mu_j(B_j)\), \(y\in A_{j+1}\) and \(a<j\), we also have
\begin{align}
 b+yx_j\in V_{j+1}&\Longrightarrow y\in V_{j+1},\label{kase:canx}\\
 y\chi_{a,j+1}\in V_{j+1}&\Longrightarrow y\in V_{j+1}.\label{kase:canchi}
\end{align}
\end{lemma}
\begin{proof}
Define depth at most zero in \(A_j\) to mean membership in \(B_j\).
Depth at most \(m+1\) means the unique expansion \(d+\lambda_j(z)\)
has \(z\) of depth at most \(m\) in \(A_{j+1}\).
Every element has finite depth by the direct finite-support expansion of \(S_j\).
Right multiplication by \(\chi_{a,j}\) preserves each depth bound, by
\eqref{kase:transport} and induction on depth, since it multiplies the finite coefficient
within \(B_j\) and the tail by \(\chi_{a,j+1}\).

Prove the assertions simultaneously for all \(j\ge n\), using depth of the
whole expression \(d+\lambda_j(z)\) in \eqref{kase:split}, and depth of \(y\)
in \eqref{kase:canx} and \eqref{kase:canchi}. At depth zero, \eqref{kase:split} says
\(d\in V_j\) if and only if \(d\in V_j\) and \(0\in V_{j+1}\).
The remaining implications are Proposition~\ref{kase:local}(2),(3) at the finite stage.
Suppose all assertions have been proved through depth \(m\).

First treat splitting at depth \(m+1\). If \(d+\lambda_j(z)\in V_j\),
then \(\mu_j(d)+zx_j\in V_{j+1}\) by \eqref{kase:transport}--\eqref{kase:Vinc}.
Here \(z\) has depth at most \(m\), so \eqref{kase:canx} at that depth gives
\(z\in V_{j+1}\). Thus \(\lambda_j(z)\in V_j\) and subtraction puts
\(d\in V_j\). The converse follows directly from \eqref{kase:Vinc}.
This establishes the new splitting bound for all \(j\).

Next write \(y=e+\lambda_{j+1}(u)\), \(e\in B_{j+1}\), \(u\in A_{j+2}\)
of depth at most \(m\). For \eqref{kase:canx} the expression in its hypothesis is
\[
 b+ex_j+\lambda_{j+1}(u\chi_{j,j+2})
\]
because \(x_j=\chi_{j,j+1}\). The tail has depth at most \(m\).
The splitting just established, now at stage \(j+1\), yields
\(b+ex_j\in V_{j+1}\) and \(u\chi_{j,j+2}\in V_{j+2}\).
The first is in \(B_{j+1}\), so Proposition~\ref{kase:local}(2) gives \(e\in V_{j+1}\).
Equation \eqref{kase:canchi} at depth \(m\) for index \(j+1\) gives
\(u\in V_{j+2}\), hence \(y\in V_{j+1}\).

For \eqref{kase:canchi} the same splitting applies to
\[
 y\chi_{a,j+1}=e\chi_{a,j+1}+\lambda_{j+1}(u\chi_{a,j+2}).
\]
Proposition~\ref{kase:local}(3) yields \(e\in V_{j+1}\) and the preceding-depth
\eqref{kase:canchi} gives \(u\in V_{j+2}\).
By \eqref{kase:Vinc} their sum lies in \(V_{j+1}\).
This proves all assertions at depth \(m+1\), finishing the induction.
\end{proof}
\subsubsection*{The order embedding}
Write \(\mu_{s,j}=\mu_{j-1}\circ\cdots\circ\mu_s\) where \(s<j\), and
\(\mu_{j,j}=\operatorname{id}\). Let \(\mathcal I_r(B_n)\) be the poset of right ideals.
\begin{proposition}[{\cite[Proposition~6.2]{Kase}}]\label{kase:order}
The submodule lattice of the right module \(A_n/pA_n\) embeds as an ordered
subposet of \(\F(\mathcal I_r(B_n))\) by assigning to a right ideal \(V_n\) containing \(p\)
the sequence
\[
 F_j(V_n)=\{b\in B_n:\mu_{n,j}(b)\in V_j\},\qquad j\ge n .
\]
In particular \(A_n/pA_n\) is Noetherian.
\end{proposition}
\begin{proof}
Each \(F_j\) is a right ideal by the ring homomorphism property and right ideal closure,
and the sequence is increasing by \eqref{kase:Vinc}. Inclusion of \(V_n\)'s preserves
inclusion of all \(V_j\)'s by \eqref{kase:Vdef}, so the map is monotone.

To prove order reflection, suppose \(F_j(V_n)\subseteq F_j(W_n)\) for all \(j\),
with \(W_n\supseteq pA_n\). Fix \(j\ge n\); for \(n\le s\le j\), put
\[
 I_s=\{b\in B_s:\mu_{s,j}(b)\in V_j\},\qquad
 J_s=\{b\in B_s:\mu_{s,j}(b)\in W_j\}.
\]
These are right ideals of \(B_s\) containing \(q_s\), as
\(\mu_{s,j}(q_s)=q_j\in V_j\cap W_j\).
The hypothesis says \(I_n\subseteq J_n\). For \(s<j\), injectivity and
composition of the maps give
\[
 I_{s+1}\cap\mu_s(B_s)=\mu_s(I_s),\qquad
 J_{s+1}\cap\mu_s(B_s)=\mu_s(J_s).
\]
Proposition~\ref{kase:local}(1) applies to these ideals of \(B_{s+1}\), since they contain
\(q_{s+1}\) satisfying \((\star_s)\). It reconstructs each ideal from its
contraction by right multiplication with \(B_{s+1}\). Hence \(I_s\subseteq J_s\)
implies \(I_{s+1}\subseteq J_{s+1}\). Induction proves
\(V_j\cap B_j=I_j\subseteq J_j=W_j\cap B_j\).
This holds for every \(j\). Iterating \eqref{kase:split} down the finite coefficient
expansion of any \(v\in V_n\) now gives \(v\in W_n\).
Thus \(V_n\subseteq W_n\), proving order reflection. The submodule correspondence
for \(A_n/pA_n\) identifies its submodules with the right ideals containing \(p\).
By Lemma~\ref{kase:finite}, \(\mathcal I_r(B_n)\) satisfies ACC, and Lemma~\ref{kase:acc}
then shows that \(A_n/pA_n\) is Noetherian.
\end{proof}

\subsection{Descent to the original ring}\label{kase:part6}
\subsubsection*{Kernel of multiplication by the new operator}
Fix \(i\ge0\) and put \(T=A_{i+1}\) (in this section \(T\) is a ring, not an
operator), \(x=x_i\). The two coefficient subrings for descent are
\[
\begin{array}{c|cc}
 &\text{ordinary}&\text{opposite}\\ \hline
 B&D_i&\phi_i(D_i)^{\mathrm{op}}\\
 S=B+xT&S_i&(\phi_i(D_i)+S_{i+1}X_i)^{\mathrm{op}}.
\end{array}
\]

In both cases, the coefficient subring \(B\) is right Noetherian by Lemma~\ref{kase:finite}.
In the ordinary case \(Bx\subseteq xD_{i+1}\) by (K3.2).
In the opposite case (K3.2) reverses to
\(\phi_i(d)^{\mathrm{op}}X_i^{\mathrm{op}}=X_i^{\mathrm{op}}d^{\mathrm{op}}\), proving \(Bx\subseteq xB_{i+1}\).
Consequently \(S\subseteq T\) is a unital subring, \(xT\subseteq S\), \(Bx\subseteq xT\).
\begin{lemma}[{\cite[Lemma~7.1]{Kase}}]\label{kase:kernel}
The right \(T\)-module \(T/xT\) is Noetherian. For every right ideal \(V\) of \(T\)
containing \(x\), we have
\[
 yx\in V\quad\Longrightarrow\quad y\in B+V.
\]
\end{lemma}
\begin{proof}
Take \(n=i+1\), \(p=x\) in Subsection~\ref{kase:part5}; \(p\in B_n\) and Lemma~\ref{kase:detect}
gives \((\star_s)\) for every \(s\ge n\), including in the opposite convention.
Proposition~\ref{kase:order} gives the Noetherian assertion.
With \(V_n=V\), decompose \(y=e+\lambda_n(z)\) with \(e\in B_n\).
As \(x=\chi_{i,n}\), \eqref{kase:transport} gives
\[
 yx=ex+\lambda_n(z\chi_{i,n+1}).
\]
If \(yx\in V\), use \eqref{kase:split} and \eqref{kase:canchi} to obtain \(ex\in V\)
and \(z\in V_{n+1}\), so \(y\equiv e\pmod V\).
Use Lemma~\ref{kase:relative} for the coefficient subring \(B\) and operator \(T'=x\)
in the ordinary ring or \(T'=-x\) in the opposite ring.
Every positive-\(T'\)-degree term in this relative expansion belongs to \(xT\subseteq V\),
as \(BT'\subseteq T' B_{i+1}\). Thus \(y\) is congruent modulo \(V\) to
\(u=\sum_{j=1}^r b_j f_j\), \(b_j\in B\), \(f_j\in K_{i+1}\). Also \(uT'\in V\),
because \(yT'\in V\) and \(V\) is a right ideal.
Using \(f_jT'=T'f_j-\partial_i f_j\), all terms \(b_jT'f_j\) belong to \(xT\),
and we get \(\sum b_j\partial_i f_j\in V\).
If \(f_j\notin K_i\), then \(\partial_i f_j\ne0\) by Subsection~\ref{kase:part1}.
Subtract
\[
 \left(\sum_\ell b_\ell\partial_i f_\ell\right)(\partial_i f_j)^{-1}f_j
\]
from \(u\). It is a member of \(V\), removes the \(j\)-th term, and preserves the
congruence to \(y\) and the hypothesis \(uT'\in V\).
After finitely many such operations the remaining \(f_j\)'s are in \(K_i\subseteq B\).
The resulting representative belongs to \(B\), as required.
\end{proof}

\subsubsection*{Restriction of scalars}
\begin{lemma}[{\cite[Lemma~7.2]{Kase}}]\label{kase:restrict}
Let \(B\subseteq S\subseteq T\) be unital subrings, \(B\) right Noetherian, and
\(x\in T\) with \(xT\subseteq S\) and \(Bx\subseteq xT\). Assume for every right
ideal \(V\) of \(T\) containing \(x\) that \(yx\in V\) implies \(y\in B+V\).
Then every Noetherian right \(T\)-module \(N\) is Noetherian on restriction to \(S\).
\end{lemma}
\begin{proof}
For a right \(T\)-module \(M\), \(H(M)=\{z\in M:zx=0\}\) is a right \(B\)-module,
since \(Bx\subseteq xT\). If \(v\in H(M)\setminus\{0\}\), its right annihilator
\(V=\{t:vt=0\}\) contains \(x\). For \(vt\in H(M)\) we have \(tx\in V\),
hence \(t=b+w\) with \(b\in B,w\in V\), and \(vt=vb\).
Conversely \(vB\subseteq H(M)\cap vT\). This proves
\[
 H(M)\cap vT=vB,\qquad H(M)/vB\hookrightarrow H(M/vT)
 \tag{K7.2}
\]
as \(B\)-modules by the quotient map.
Starting with \(M=N\), whenever \(H(M)\ne0\) choose such a \(v\) and replace
\(M\) by \(M/vT\). The corresponding kernels in \(N\) strictly increase, so the process terminates by ACC over \(T\).
The final \(H(M)\) is zero. Backwards, \(vB\) is cyclic over the right Noetherian
ring \(B\) and the quotient in (K7.2) embeds in a Noetherian \(B\)-module.
The exact sequence for \(vB\subseteq H(M)\) proves that \(H(M)\) is Noetherian
over \(B\) at each step. The same reasoning applies to any \(T\)-quotient of \(N\).

For a right \(S\)-submodule \(Y\subseteq N\), let
\(C(Y)=\{z\in N:zT\subseteq Y\}\), the largest \(T\)-submodule contained in \(Y\).
In an increasing sequence of \(S\)-submodules, \(C(Y)\) is increasing and stabilizes
since \(N\) is Noetherian over \(T\), say at \(C\).
For each remaining \(Y\), \(YxT\subseteq Y\), because \(xT\subseteq S\).
It follows that \(yx\in C\) for \(y\in Y\), so \(Y/C\subseteq H(N/C)\).
These are \(B\)-submodules and stabilize because \(H(N/C)\) is Noetherian over \(B\).
Thus the original sequence stabilizes.
\end{proof}

\subsubsection*{Descent of a cyclic quotient}
\begin{proposition}[{\cite[Proposition~7.3]{Kase}}]\label{kase:descent}
For \(p\in A_i\), if \(T/pT\) is Noetherian over \(T=A_{i+1}\) on the right,
then \(A_i/pA_i\) is Noetherian over \(A_i\) on the right.
\end{proposition}
\begin{proof}
In the ordinary column \(S=A_i\). Lemmas~\ref{kase:kernel} and \ref{kase:restrict}
show that \(T/pT\) and \(T/xT\) are Noetherian over \(S\).
Since \(xT\subseteq S\), the right \(S\)-module \(T/S\) is an image of \(T/xT\).
Left multiplication by \(p\) gives a surjection \(T/S\to pT/pS\), well defined
and right \(S\)-linear. The exact sequence
\[
 0\longrightarrow pT/pS\longrightarrow T/pS\longrightarrow T/pT\longrightarrow0
\]
shows that \(T/pS\) is Noetherian over \(S\). Its submodule \(S/pS\) has the
desired property.

In the opposite column \(A_i=B_i+Tx\) and \(S=B+xT\).
There is an isomorphism \(\rho:A_i\to S\) determined by
\[
 \rho(a^{\mathrm{op}}+tx)=\phi_i(a)^{\mathrm{op}}+xt\quad(a\in D_i,\ t\in T),
 \qquad xd=\rho(d)x\quad(d\in A_i).
\]
To see the second equality, in the opposite ring (K3.2) reads
\(x a^{\mathrm{op}}=\phi_i(a)^{\mathrm{op}}x\), and \(x(tx)=(xt)x\).
The formula is well defined because the expansion \(B_i\oplus Tx\) is direct
and \(t\) is uniquely determined by cancellation of \(x\).
The identity \(xd=\rho(d)x\) and cancellation of \(x\ne0\) show additivity,
multiplicativity, unitality and injectivity; the formula shows surjectivity
onto \(B+xT\).
By Lemmas~\ref{kase:kernel} and \ref{kase:restrict}, restrict \(T/pT\) to \(S\), then
make it an \(A_i\)-module via \(\rho\). The map
\[
 T/pT\longrightarrow A_i/pA_i,\qquad t+pT\longmapsto tx+pA_i
\]
is well defined because \(pTx\subseteq pA_i\).
It is right \(A_i\)-linear: \((tx)d=t\rho(d)x\) for \(d\in A_i\).
Its image \((Tx+pA_i)/pA_i\) is Noetherian.
Its cokernel is a quotient of \(A_i/Tx\cong B_i\), since \(Tx\) is a two-sided
ideal in \(A_i\) by the opposite-ring version of Subsection~\ref{kase:part3}.
The regular right \(B_i\)-module is Noetherian. Viewed over \(A_i\) via the
surjection it has exactly the same submodules, and so does any such quotient.
The image and cokernel give the result by the exact sequence of \(A_i\)-modules.
\end{proof}

\subsubsection*{Both Noetherian conditions}
We now obtain Kase's conclusion \cite[Corollary~7.4]{Kase}.
Take \(0\ne p\in A_0\). There is an \(m\) with \(p\in B_m\), since
\(R\subseteq\bigcup_mD_m\) and likewise for the opposite ring. At \(n=m+1\),
Lemma~\ref{kase:detect} provides \((\star_s)\) for every \(s\ge n\).
Proposition~\ref{kase:order} shows that \(A_n/pA_n\) is a Noetherian right \(A_n\)-module.
The element \(p\) lies in every \(A_i\) because \(A_0\subseteq A_i\).
Apply Proposition~\ref{kase:descent} \(n\) times, ending at \(A_0/pA_0\).
Any increasing sequence of right ideals of \(A_0\) either remains zero or
eventually contains some nonzero \(p\). In the latter case the tail maps into
the Noetherian module \(A_0/pA_0\), and stabilizes there, hence also in \(A_0\).
In the ordinary column this proves \(R\) is right Noetherian; in the opposite
column it proves \(R^{\mathrm{op}}\) right Noetherian, i.e. \(R\) left Noetherian.

\bigskip
\noindent\textit{Acknowledgements.} OpenAI ChatGPT assisted with some aspects of this study, including discussions of mathematical results, proof checking, literature searches, and manuscript preparation. The author takes full responsibility for the work.

\begingroup
\renewcommand{\baselinestretch}{1.20}\selectfont

\endgroup
\end{document}